%% file: PAPER.tex
\documentclass[preprint,12pt]{elsarticle}
\usepackage{geometry,placeins,capt-of,float}
\usepackage[T1]{fontenc}
\usepackage{lmodern}
\usepackage{microtype}
\usepackage{amsmath,amssymb,amsfonts,amsthm,mathtools,bm}
\usepackage{graphicx,booktabs,array,tabularx,enumitem}
\usepackage{pgfplots}
\pgfplotsset{compat=1.18}
\usepackage[dvipsnames]{xcolor}
\usepackage[most]{tcolorbox}
\usepackage{hyperref}
\hypersetup{colorlinks=true,linkcolor=MidnightBlue,citecolor=MidnightBlue,
 urlcolor=MidnightBlue,pdftitle={Localizable primal and ultraweak RVPINNs for diffusion--advection--reaction equations},
 pdfauthor={Francisca Alvarez; Paulina Sepulveda; Sebastian Jara; Sergio Rojas}}
\usepackage[nameinlink,capitalise,noabbrev]{cleveref}

\makeatother
\journal{Computer Methods in Applied Mechanics and Engineering}

\theoremstyle{plain}
\newtheorem{theorem}{Theorem}[section]
\newtheorem{Lem}[theorem]{Lemma}
\newtheorem{Prop}[theorem]{Proposition}
\newtheorem{Coro}[theorem]{Corollary}
\theoremstyle{definition}

\theoremstyle{remark}
\newtheorem{Rem}[theorem]{Remark}
\newtheorem{assumption}[theorem]{Assumption}

\newcommand{\Div}{\operatorname{div}}
\newcommand{\gradT}{\nabla_h}
\newcommand{\divT}{\Div_h}
\newcommand{\Th}{\Omega_h}
\newcommand{\Sk}{\mathcal{S}_h}

\newcommand{\tr}{\gamma}
\newcommand{\trn}{\gamma_n}

\newcommand{\U}{\mathbf{U}}
\newcommand{\V}{\mathbf{V}}
\newcommand{\Vh}{\mathbf{V}_h}
\newcommand{\UP}{\mathbf{U}_{\mathrm{P}}}
\newcommand{\VP}{\mathbf{V}_{\mathrm{P}}}
\newcommand{\VPh}{\mathbf{V}_{\mathrm{P},h}}
\newcommand{\UU}{\mathbf{U}_{\mathrm{U}}}
\newcommand{\VU}{\mathbf{V}_{\mathrm{U}}}
\newcommand{\VUh}{\mathbf{V}_{\mathrm{U},h}}

\newcommand{\CPi}{C_{\Pi}}

\newcommand{\resnorm}[1]{\|R(#1)\|_{\V'}}
\newcommand{\Cgrad}{C_{\mathrm{grad}}}
\newcommand{\Cvol}{C_{\mathrm{vol}}}
\newcommand{\Ctr}{C_{\mathrm{bnd}}}

\newcommand{\finalrev}[1]{{\color{ForestGreen}#1}}

\input{numbers/findings}

\input{numbers/paired-comparisons}
\begin{document}
\begin{frontmatter}
\title{Localizable primal and ultraweak RVPINNs for diffusion--advection--reaction equations\tnoteref{funding}}
\tnotetext[funding]{F.A. acknowledges the funding provided by ANID–Human Capital Sub-directorate/National Doctoral Scholarship/2024–21242175. P.S. acknowledges the support of the European Union's Horizon Europe research and innovation programme under the Marie Sk\l{}odowska-Curie Actions (MSCA-SE, grant agreement No.~101342459, MOST-PINN). S.J. acknowledges financial support from ANID–Subdirección de Capital Humano/Doctorado Nacional/2023–21231936. S.R. was partially supported by ANID through FONDECYT Project 1240643 and by the National Center for Artificial Intelligence (CENIA FB210017), Basal ANID.}
\author[inst1]{Francisca Alvarez}
\ead{alvarezt.francisca@gmail.com}
\author[inst1]{Paulina Sep\'ulveda}
\ead{paulina.sepulveda@pucv.cl}

\author[inst2]{Sebasti\'an Jara}
\ead{jarac.sebastian@gmail.com}
\author[inst3]{Sergio Rojas}
\ead{sergio.rojas@monash.edu}
\address[inst1]{Instituto de Matem\'aticas, Pontificia Universidad Cat\'olica de Valpara\'iso, Chile}
\address[inst2]{Departamento de Inform\'atica, Universidad T\'ecnica Federico Santa Mar\'ia, Chile}
\address[inst3]{School of Mathematics, Monash University, Australia}

\begin{abstract}
We develop primal and ultraweak robust variational physics-informed neural network formulations for stationary diffusion--advection--reaction equations. A single network approximates the scalar field and its diffusive flux through separate outputs. In the primal formulation, the flux supplies the normal trace on the mesh skeleton. In the ultraweak formulation, both fields enter as volume unknowns and induce their own traces. For coefficient-weighted broken test spaces, we derive elementwise bounds for the residual left unresolved by polynomial tests. Combined with a local bound for weak enforcement of Dirichlet conditions, these yield a posteriori reliability estimates for the weighted scalar gradient and volume-flux errors under exact integration, with mesh-independent constants that may depend on the PDE coefficients. An orthogonal decomposition of the ultraweak constitutive residual allows us to combine its resolved contribution and the computable bound for its unresolved part into a single constitutive penalty, leaving only local scalar Riesz solves.Both resulting training objectives require only first spatial derivatives of the network outputs. Two-dimensional numerical experiments assess their performance on smooth solutions, an advective outflow layer, and a fitted material interface, illustrating the advantage of independent flux approximation at the interface and the benefits and limitations of test-mesh refinement under fixed CPU budgets. On a selected multiscale Poisson problem, both variational losses also yield lower median field errors than neural first-order least squares at a common training budget.

\end{abstract}


\end{frontmatter}
\thispagestyle{plain}


\section{Introduction}\label{sec:intro}

While neural networks provide a flexible nonlinear approximation class for partial differential equations (PDEs), the choice of training objective determines which components of the residual are measured and which error norms can be controlled. Physics-informed neural networks (PINNs) enforce the strong form of the differential equation at collocation points~\cite{raissi2019physics}. Variational approaches minimize an energy~\cite{e2018deep} or test the equation against a prescribed finite-dimensional space, as in variational PINNs (VPINNs) and their $hp$ variants~\cite{kharazmi2019variational,kharazmi2021hp,berrone2022solving,berrone2022variational}. Other approaches include the deep Galerkin method~\cite{sirignano2018dgm} and Fourier neural operators for families of PDEs~\cite{li2020fourier}. Here we consider residual minimization for a given boundary value problem.

{Robust variational physics-informed neural networks (RVPINNs) minimize a discrete dual norm of the variational residual~\cite{Rojas2024rvpinns}. The Riesz representative of the residual is computed with respect to a prescribed discrete test inner product, so under exact integration the loss value is independent of the chosen test basis. The test inner product specifies how the residual moments are weighted; sensitivity of gradient-based training to scale differences is a separate issue~\cite{wang2021understanding,krishnapriyan2021characterizing}. Nevertheless, two limitations remain. First, restricting the test space leaves part of the residual unresolved, so a small discrete loss alone need not imply a small error. Second, computing the discrete Riesz representative generally requires a globally coupled Gram solve when the test space or its inner product couples degrees of freedom across elements. The first limitation motivates adaptive test-space refinement for RVPINNs with the aim of keeping the unresolved part of the residual under control during training~\cite{udomworarat2026adaptive}. The a posteriori framework in~\cite{fuhrer2025posteriori} addresses the same limitation by supplementing the discrete dual residual with a computable bound for the unresolved part. Its broken primal formulation already admits the normal flux on the mesh skeleton as an independent trial variable. However, the computable estimate of Section~4.3 of that work specializes to the flux $A\nabla w$ derived from the scalar approximation $w$, where $A$ is the diffusion tensor on the domain $\Omega$. In particular, it requires
$A\nabla w\in\mathbf H(\Div;\Omega)$, a condition
that is not guaranteed by $w\in H^1(\Omega)$.
In contrast, our approach retains the flux as an
independent trial field in $\mathbf H(\Div;\Omega)$
and accounts for its constitutive mismatch with
$A\nabla w$ through the residual.}

We consider well-posed mesh-dependent variational formulations at the continuous level, whose broken test spaces and elementwise inner products allow the discrete Riesz problems to be solved locally. The resulting broken primal and ultraweak variational structures originate in the discontinuous Petrov--Galerkin (DPG) methodology~\cite{demkowicz2025dpg}. Related developments include adaptive conforming finite elements based on residual minimization in nonconforming discrete dual norms~\cite{calo2020adaptive,cier2021automatic}, residual minimization with enriched tests~\cite{hasbani2023adaptive, carrasco2026parameter}, projections and regularizations of rough functionals in discrete dual norms~\cite{millar2022projection,muga2026source}, space--time variational formulations~\cite{demkowicz2017spacetime,los2023solver}, neural approximation of optimal tests~\cite{uriarte2023deep}, and DPG-inspired neural discretizations~\cite{shang2022deep}. Unlike classical DPG finite element trial spaces, however, the neural trial fields considered here belong to a nonlinear approximation set with shared network parameters, and their skeleton traces are induced by the network outputs rather than introduced as independent neural degrees of freedom. Consequently, the discrete Riesz problems and the remaining test-space calculations decouple element by element, whereas the network optimization remains globally coupled through the shared parameters.

{We formulate and analyze two residual-minimization schemes using a $(1+d)$-output neural network $(w_\theta,\mathbf q_\theta)$, where $d$ is the spatial dimension and $\theta$ collects the network parameters.} The scalar output approximates the exact scalar solution $u$ and the vector output independently approximates its diffusive flux $\mathbf q^*=A\nabla u$. Independent flux approximation is also used in neural first-order least-squares methods, including for transmission problems~\cite{cai2020deep,duquesalazar2026robust}. {Our contribution is to derive, for neural network trial fields, computable local bounds for the unresolved part of the variational residual.} Unlike the scalar-output estimate discussed above, the resulting first-derivative losses do not require $A\nabla w$ to belong to $\mathbf H(\Div;\Omega)$. Unlike first-order least squares, the equilibrium contributions use local discrete dual norms supplemented by weighted bounds for the unresolved residual.
\begin{enumerate}
  \item \emph{Primal and ultraweak formulations.} For stationary diffusion--advection--reaction equations, we establish stability in coefficient-weighted norms. The primal formulation couples the scalar field to the normal trace of the flux and directly controls the scalar energy error and the normal-trace error. Ultraweak takes both fields as volume unknowns, together with their induced traces, and directly controls the scalar $L^2$ error and the weighted volume-flux error.
  \item \emph{Computable bounds for the unresolved residual.} For primal we obtain a complement involving element and facet terms and an alternative volume bound requiring only first derivatives. For ultraweak, an elementwise orthogonal identity combines the squared resolved vector residual and the squared bound for its unresolved part into the squared constitutive defect. With equal unit weights, only local scalar Riesz solves are needed, and the constitutive penalty together with ultraweak reliability also provides scalar gradient control. Both implemented objectives use first derivatives. Their resolved scalar moments differ by the constitutive defect's action on the test gradients. The square roots of the two implemented losses are equivalent, within a factor of two at any common admissible field.
  \item \emph{Weak enforcement of Dirichlet conditions.} We incorporate the local upper bound for the fractional boundary trace norm from~\cite[Remark~11]{fuhrer2025posteriori} into the reliability estimates for both formulations, using boundary facet projections~\cite{aurada2013projection,ern2021finite}. The estimates hold for each admissible network field under exact integration. Their constants are independent of mesh size and may depend on the PDE coefficients. We do not establish parameter-uniform bounds or convergence of the optimization or refinement procedure; the numerical checks of quadrature and training are diagnostics rather than a certification of these properties.
  \item \emph{Numerical comparison.} Smooth Poisson and variable-coefficient problems provide fixed-mesh verification against a one-output reference. An advective outflow layer tests whether refining the test mesh after a training plateau improves on continued coarse-mesh training at the same CPU budget. A fitted material interface tests whether the independent flux recovers the one-sided normal traces where the scalar gradient jumps. Both refinement experiments use bulk marking~\cite{dorfler1996convergent}. A directional multiscale Poisson problem compares both losses with neural first-order least squares using the same three-output network.
\end{enumerate}

In the remainder of this paper, Sections~\ref{sec:general} and~\ref{sec:model_problem} introduce the residual estimate and the model problem. Sections~\ref{sec:primal} and~\ref{sec:ultraweak} derive the primal and ultraweak estimates. Sections~\ref{sec:comparison} and~\ref{sec:bc} introduce the boundary contribution, compare the losses and establish reliability under weak enforcement of Dirichlet conditions. Section~\ref{sec:numerics} reports the numerical experiments in 2D, and Section~\ref{sec:conclusion} summarizes the conclusions.

\section{Abstract Residual minimization with broken tests}\label{sec:general}

Let $\U$ and $\V$ be real Hilbert spaces endowed with the inner products $(\cdot,\cdot)_{\U}$ and $(\cdot,\cdot)_{\V}$ and their induced norms $\|\cdot\|_{\U}$ and $\|\cdot\|_{\V}$, respectively. We denote their topological duals by $\U'$ and $\V'$, with duality pairing $\langle\cdot,\cdot\rangle$. Given a linear operator $B:\U\to\V'$ and a right-hand side $F\in\V'$, define
$$
 b(\mathbf z,\mathbf v):=\langle B\mathbf z,\mathbf v\rangle
 \qquad\forall\,\mathbf z\in\U,\ \forall\,\mathbf v\in\V.
$$
We consider the variational problem: find $\mathbf u\in\U$ such that
\begin{equation}\label{eq:abstract_problem}
 b(\mathbf u,\mathbf v)=\langle F,\mathbf v\rangle
 \qquad\forall\,\mathbf v\in\V,
\end{equation}
under the following assumptions:
\begin{enumerate}[label=\emph{(\roman*)}]
 \item There exists $\alpha>0$ such that
 \begin{equation}\label{eq:abstract_continuity}
  |b(\mathbf z,\mathbf v)|
  \le\alpha\|\mathbf z\|_{\U}\|\mathbf v\|_{\V}
  \qquad\forall\,\mathbf z\in\U,\ \forall\,\mathbf v\in\V.
 \end{equation}

 \item There exists $\beta>0$ such that
 \begin{equation}\label{eq:abstract_infsup}
  \inf_{0\ne\mathbf z\in\U}\sup_{0\ne\mathbf v\in\V}
  \frac{|b(\mathbf z,\mathbf v)|}
       {\|\mathbf z\|_{\U}\|\mathbf v\|_{\V}}
  \ge\beta.
 \end{equation}

 \item The adjoint  $B':\V\to\U'$ is injective, that is,
\begin{equation}\label{eq:abstract_adjoint_injectivity}
  b(\mathbf z,\mathbf v)=0\quad\forall\,\mathbf z\in\U
  \qquad\Longrightarrow\qquad
  \mathbf v=0.
 \end{equation}
\end{enumerate}
The Banach--Ne\v{c}as--Babu\v{s}ka theorem then guarantees that problem~\eqref{eq:abstract_problem} has a unique solution for every $F\in\V'$~\cite{babuska1971error,ern2004theory}.

\begin{Prop}[Continuous error--residual equivalence]\label{prop:continuous_error}
Let $\mathbf u\in\U$ be the solution of~\eqref{eq:abstract_problem},  and let $\alpha$ and $\beta$ be the continuity and inf--sup constants in~\eqref{eq:abstract_continuity} and~\eqref{eq:abstract_infsup}, respectively. For any $\mathbf w\in\U$, define the residual
$$
 R(\mathbf w):=F-B\mathbf w\in\V'.
$$
Then, the following estimate holds:
\begin{equation}\label{eq:error_residual_equivalence}
 \beta\|\mathbf u-\mathbf w\|_{\U}
 \le\resnorm{\mathbf w}
 \le\alpha\|\mathbf u-\mathbf w\|_{\U}.
\end{equation}
\end{Prop}

\begin{proof}
The bounds follow directly from $R(\mathbf w)=B(\mathbf u-\mathbf w)$ and the continuity and inf--sup conditions.
\end{proof}

\subsection{Discrete Dual Residual and Local Gram Representation}\label{sec:abstract_estimator}
Motivated by the residual-splitting estimate in~\cite[Theorem~1]{fuhrer2025posteriori},
we consider a finite-dimensional discrete test space $\Vh\subset\V$ equipped with the
norm inherited from $\V$. Let $\Pi_h:\V\to\Vh$ be a bounded projection, and denote
its operator norm by  $\CPi=\|\Pi_h\|_{\mathcal L(\V,\V)}$. For any $\mathbf w\in\U$, we define the discrete residual and the unresolved residual, respectively, as
\begin{align}
  \eta_h(\mathbf{w}) &:= \sup_{0 \ne \mathbf{v}_h \in \Vh} \frac{|\langle R(\mathbf{w}), \mathbf{v}_h \rangle|}{\|\mathbf{v}_h\|_{\V}}, \label{eq:eta} \\
  \mu_h(\mathbf{w}) &:= \sup_{0 \ne \mathbf{v} \in \V} \frac{|\langle R(\mathbf{w}), \mathbf{v} - \Pi_h\mathbf{v} \rangle|}{\|\mathbf{v}\|_{\V}}. \label{eq:mu}
\end{align}

\begin{Prop}[Residual splitting]\label{prop:abstract_estimator}
{For every $\mathbf{w}\in\U$, the discrete and unresolved residuals~\eqref{eq:eta}--\eqref{eq:mu} satisfy
\begin{equation}\label{eq:abstract_error_eta_mu}
 \frac{\eta_h(\mathbf{w})}{\alpha}
 \le \|\mathbf{u}-\mathbf{w}\|_{\U}
 \le \frac{\CPi\,\eta_h(\mathbf{w}) + \mu_h(\mathbf{w})}{\beta}.
\end{equation}}
\end{Prop}

\begin{proof}
Apply~\cite[Theorem~1]{fuhrer2025posteriori} with the inherited test norm and use~\eqref{eq:error_residual_equivalence}.
\end{proof}

The discrete Riesz representative of $R(\mathbf w)$ is the unique $\mathbf r_h\in\Vh$ satisfying
$$
 (\mathbf r_h,\mathbf v_h)_{\V}=\langle R(\mathbf w),\mathbf v_h\rangle
 \qquad\forall\,\mathbf v_h\in\Vh.
$$
In particular, $\eta_h(\mathbf w)=\|\mathbf r_h\|_{\V}$. To localize this discrete Riesz problem, we make the following assumption.

\begin{assumption}[Elementwise decomposition of the discrete test space]
Let $\Omega$ be the computational domain. There exists a conforming mesh $\Th$ of $\Omega$ such that
$$
  \Vh=\prod_{K\in\Th}\Vh(K)\subset\V,
$$
where $\Vh(K)$ is a finite-dimensional local test space whose functions are extended by zero outside $K$. Moreover, there are local inner products $(\cdot,\cdot)_{\Vh(K)}$ such that
$$
  (\mathbf v_h,\boldsymbol\varphi_h)_{\V}
  =\sum_{K\in\Th}
  (\mathbf v_h|_K,\boldsymbol\varphi_h|_K)_{\Vh(K)}
  \qquad\forall\,\mathbf v_h,\boldsymbol\varphi_h\in\Vh.
$$
\end{assumption}

Under this assumption, the discrete dual norm admits a local
representation. Let $\{v_{K,i}\}_{i=1}^{N_K}$ be a basis of
$\Vh(K)$. Define the local Gram matrix and residual vector by
$$
  (G_K)_{ij}:=(v_{K,j},v_{K,i})_{\V},
  \qquad
  (\mathsf r_K(\mathbf w))_i
  :=\langle R(\mathbf w),v_{K,i}\rangle.
$$
Since basis functions associated with distinct elements are orthogonal, the global Gram matrix is block diagonal, with
blocks $G_K$. The local Riesz coefficients are given by $G_K^{-1}\mathsf r_K(\mathbf w)$. Consequently, the discrete residual norm can
be evaluated elementwise as
\begin{equation}\label{eq:local_eta}
  \eta_h(\mathbf w)^2
  =\sum_{K\in\Th}
  \mathsf r_K(\mathbf w)^{\mathsf T}
  G_K^{-1}\mathsf r_K(\mathbf w).
\end{equation}
{The Gram-matrix representation of the discrete dual norm is the basis of the RVPINN loss~\cite{Rojas2024rvpinns}. Here, the elementwise decomposition of the test space and its inner product allows for its local evaluation.}

In this setting, the goal of a posteriori estimation
~\cite{verfurth2013posteriori} is to construct a computable
quantity $\rho_h(\mathbf w)\ge0$ and a mesh-independent constant
$C_\rho>0$ such that
$\mu_h(\mathbf w)\le C_\rho\rho_h(\mathbf w)$.
Combining this bound with Proposition~\ref{prop:abstract_estimator}
yields the following upper bound in terms of computable residual quantities
$$
\|\mathbf{u}-\mathbf{w}\|_{\U}
\le \frac{1}{\beta}
\big(\CPi\,\eta_h(\mathbf{w})+
C_\rho\,\rho_h(\mathbf{w})\big).
$$
The residual quantities are computable under exact integration; obtaining a numerical upper bound for the error also requires bounds for the constants.
Since $\eta_h$ admits the local representation
\eqref{eq:local_eta}, this motivates the augmented loss
$\eta_h^2+\rho_h^2$, which incorporates both the resolved
discrete residual and an estimate of its unresolved
component. The same
residual-splitting argument applies with equivalent discrete test norms; see~\cite[Theorem~1 and Remark~2]{fuhrer2025posteriori}.

\section{Model Problem and Broken Trace Setting}\label{sec:model_problem}

\subsection{Diffusion--advection--reaction model and assumptions}
Let $\Omega \subset \mathbb{R}^d$, $d \in \{2, 3\}$, be a bounded, connected Lipschitz polytope with boundary $\Gamma := \partial\Omega$. We consider the stationary boundary value problem
\begin{equation}\label{eq:model_problem}
  \begin{cases}
    -\Div(A\nabla u) + \boldsymbol{b} \cdot \nabla u + c u = f & \text{in } \Omega, \\
    u = 0 & \text{on } \Gamma.
  \end{cases}
\end{equation}
Throughout, $(\cdot,\cdot)_D$ and $\|\cdot\|_D$ denote the scalar or vector $L^2(D)$ inner product and norm, respectively, with the surface measure when $D$ is a boundary or facet. For a domain $D$, we write
$$
 \mathbf H(\Div;D)=\{\mathbf p\in L^2(D)^d:\Div\mathbf p\in L^2(D)\},
$$
with the divergence taken in the distributional sense.
We assume that the diffusion tensor satisfies $A \in L^\infty(\Omega; \mathbb{R}_{\mathrm{sym}}^{d \times d})$ and is uniformly elliptic: there exist constants $0 < a_{\min} \leq a_{\max} < \infty$ such that
\begin{equation}\label{eq:A_ellipticity}
  a_{\min}|\xi|^2 \leq \xi^{\mathsf{T}} A(x)\xi \leq a_{\max}|\xi|^2 \qquad \text{for a.e.\ } x \in \Omega,\ \forall\,\xi \in \mathbb{R}^d.
\end{equation}
For the lower-order coefficients and right-hand side, we assume
\begin{equation}\label{eq:adr_coefficients}
  \boldsymbol{b} \in W^{1,\infty}(\Omega; \mathbb{R}^d), \quad c \in L^\infty(\Omega), \quad f \in L^2(\Omega), \quad c_0 := c - \tfrac{1}{2}\Div\boldsymbol{b} \geq 0 \quad \text{a.e.\ in } \Omega.
\end{equation}
Set $b_\infty := \|\boldsymbol{b}\|_{L^\infty(\Omega)}$, $c_\infty := \|c\|_{L^\infty(\Omega)}$, and let $C_P > 0$ denote a Poincar\'e constant satisfying $\|v\|_\Omega \leq C_P \|\nabla v\|_\Omega$ for all $v \in H^1_0(\Omega)$. 

The standard primal weak bilinear form $a : H^1(\Omega) \times H^1(\Omega) \to \mathbb{R}$ is given by
\begin{equation}\label{eq:adr_weak_form}
  a(u, v) := (A\nabla u, \nabla v)_\Omega + (\boldsymbol{b} \cdot \nabla u + c u, v)_\Omega.
\end{equation}
For any $v \in H^1_0(\Omega)$, integration by parts in the advection term yields
\begin{equation*}
  a(v, v) = (A\nabla v, \nabla v)_\Omega + (c_0 v, v)_\Omega \geq a_{\min}\|\nabla v\|_\Omega^2,
\end{equation*}
while for $u,v\in H^1_0(\Omega)$, $|a(u, v)| \leq (a_{\max} + C_P b_\infty + C_P^2 c_\infty)\|\nabla u\|_\Omega \|\nabla v\|_\Omega$. By the Lax--Milgram lemma~\cite{ern2004theory}, there exists a unique weak solution $u \in H^1_0(\Omega)$ satisfying $a(u, v) = (f, v)_\Omega$ for all $v \in H^1_0(\Omega)$.

Throughout the paper, we adopt the positive-gradient diffusive flux convention
\begin{equation}\label{eq:flux_convention}
  \mathbf{q}^* := A\nabla u.
\end{equation}
Since $\Div\mathbf{q}^* = \boldsymbol{b} \cdot \nabla u + c u - f \in L^2(\Omega)$, the exact flux belongs to $\mathbf{H}(\Div; \Omega)$ even when $A$ has jump discontinuities across interfaces and $u \notin H^2(\Omega)$. 

\subsection{First-order system and residuals}
\label{sec:first_order_system}
Using the flux variable $\mathbf q^*$, problem
\eqref{eq:model_problem} can be rewritten as the
first-order system
\begin{equation}\label{eq:first_order_adr}
  \left\{
  \begin{aligned}
    A^{-1}\mathbf{q}^* - \nabla u &= \mathbf{0}, && \text{in }\Omega, \\
    -\Div\mathbf{q}^* + \boldsymbol{b}\cdot A^{-1}\mathbf{q}^* + cu &= f, && \text{in }\Omega, \\
    u &= 0, && \text{on }\Gamma.
  \end{aligned}
  \right.
\end{equation}
The first equation is the constitutive relation, whereas
the second expresses equilibrium. This formulation
provides the starting point for the primal and ultraweak
variational formulations considered below.

For a generic approximation
$(w,\mathbf p)\in H^1(\Omega)\times\mathbf H(\Div;\Omega)$,
we define the constitutive defect and the equilibrium residual by
\begin{equation}\label{eq:residuals}
  \begin{aligned}
    \mathbf d &:= \mathbf p-A\nabla w, \qquad
    r_{\mathrm{eq}} &:= f+\Div\mathbf p
      -\boldsymbol b\cdot\nabla w-cw.    
  \end{aligned}
\end{equation}
{The equilibrium residual associated with the second equation of~\eqref{eq:first_order_adr}, which appears in the ultraweak variational formulation, is obtained by replacing $\nabla w$ by $A^{-1}\mathbf p$ in the advection term, namely}
\begin{equation}\label{eq:flux_equilibrium_residual}
  r_{\mathrm{eq,U}}
  :=r_{\mathrm{eq}}-\boldsymbol b\cdot A^{-1}\mathbf d.
\end{equation}
The two residuals coincide when the constitutive relation is satisfied, but may differ for a generic approximation.

\subsection{Mesh and functional setting}\label{sec:traces}
Let $\Th$ denote a conforming, shape-regular partition of $\Omega$ into closed affine simplices $K$ such that $\overline{\Omega} = \bigcup_{K \in \Th} K$, with shape-regularity parameter $\kappa$. For each element $K \in \Th$, let $h_K := \operatorname{diam}(K)$ and set $h := \max_{K \in \Th} h_K$. The sets of interior and boundary facets are denoted by $\mathcal{F}_{\mathrm{int}}$ and $\mathcal{F}_\Gamma$, respectively. We write $\Sk$ for the mesh skeleton formed by the collection of element boundaries $\partial K$, counted separately from each adjacent element; norms and duality pairings over $\Sk$ follow this elementwise convention, including on $\mathcal{F}_\Gamma$. For each $K\in\Th$, $\mathbf n_K$ denotes the outward
unit normal on $\partial K$. We use $\mathbf n$ to
denote the corresponding elementwise normal on $\Sk$,
so that $\mathbf n|_{\partial K}=\mathbf n_K$.

We introduce the broken Sobolev and mixed spaces (see~\cite{brezis2011functional,brezzi1991mixed}) 
\begin{equation}\label{eq:broken_H1}
  \begin{aligned}
    H^1(\Th) &:= \{v \in L^2(\Omega) : v|_K \in H^1(K) \text{ for all } K \in \Th\}, \\
    \mathbf{H}(\Div; \Th) &:= \{\boldsymbol{\tau} \in L^2(\Omega)^d : \boldsymbol{\tau}|_K \in \mathbf{H}(\Div; K) \text{ for all } K \in \Th\},
  \end{aligned}
\end{equation}
equipped with the corresponding broken norms
\begin{equation}\label{eq:broken_Hdiv}
  \|v\|_{1,\Th}^2 := \sum_{K \in \Th} \big(\|v\|_K^2 + \|\nabla v\|_K^2\big), \qquad
  \|\boldsymbol{\tau}\|_{\Div,\Th}^2 := \sum_{K \in \Th} \big(\|\boldsymbol{\tau}\|_K^2 + \|\Div\boldsymbol{\tau}\|_K^2\big).
\end{equation}
Since $A$ is symmetric and uniformly positive definite,
we denote by $A^{1/2}$ its symmetric positive definite
square root and by $A^{-1/2}$ its inverse.
For each element $K\in\Th$, we define the local spectral
bounds of the diffusion tensor $A$ by
\begin{equation}\label{eq:local_A_bounds}
  a_{\min,K}
  := \operatorname*{ess\,inf}_{x\in K}
  \lambda_{\min}(A(x)), \qquad
  a_{\max,K}
  := \operatorname*{ess\,sup}_{x\in K}
  \lambda_{\max}(A(x)).
\end{equation}
Here, $\lambda_{\min}$ and $\lambda_{\max}$ denote the smallest and largest eigenvalues, respectively.
For the coefficient-weighted formulations below, we introduce the local weighted norms
\begin{equation}\label{eq:weighted_broken_norms}
  \|v\|_{1,A,K}^2 := \|v\|_K^2 + (A\nabla v, \nabla v)_K, \qquad \|\boldsymbol{\tau}\|_{\Div,A^{-1},K}^2 := (A^{-1}\boldsymbol{\tau}, \boldsymbol{\tau})_K + \|\Div\boldsymbol{\tau}\|_K^2,
\end{equation}
together with their broken global counterparts $\|v\|_{1,A,\Th}^2 := \sum_{K \in \Th} \|v\|_{1,A,K}^2$ and $\|\boldsymbol{\tau}\|_{\Div,A^{-1},\Th}^2 := \sum_{K \in \Th} \|\boldsymbol{\tau}\|_{\Div,A^{-1},K}^2$. For $v\in H^1(\Omega)$ we also write $\|v\|_{1,A,\Omega}:=\|v\|_{1,A,\Th}$. By~\eqref{eq:A_ellipticity}, these weighted norms are equivalent to the unweighted broken $H^1$ and $\mathbf{H}(\Div)$ norms, with equivalence constants depending on $a_{\min}$ and $a_{\max}$. Retaining the $L^2(K)$ term in $\|\cdot\|_{1,A,K}$ ensures that the local test norm also controls functions that are constant on $K$. Throughout, $\gradT$ and $\divT$ denote the elementwise gradient and divergence operators.

The scalar and normal trace operators on the skeleton $\Sk$ are
defined through elementwise Green identities. For
$\mathbf{q}\in\mathbf{H}(\Div;\Omega)$ and $v\in H^1(\Th)$,
the normal trace is defined by
\begin{equation}\label{eq:normal_trace_definition}
  \langle \trn(\mathbf{q}),v\rangle_{\Sk}
  :=\sum_{K\in\Th}
  \big((\Div\mathbf{q},v)_K+(\mathbf{q},\nabla v)_K\big).
\end{equation}
Similarly, for $w\in H^1(\Omega)$ and
$\boldsymbol{\tau}\in\mathbf{H}(\Div;\Th)$, the scalar trace is
defined by
\begin{equation}\label{eq:scalar_trace_definition}
  \langle \tr(w),\boldsymbol{\tau}\cdot\mathbf{n}\rangle_{\Sk}
  :=\sum_{K\in\Th}
  \big((w,\Div\boldsymbol{\tau})_K+
  (\nabla w,\boldsymbol{\tau})_K\big).
\end{equation}
The corresponding scalar and normal trace spaces are defined as
the ranges of these operators:
\begin{equation}\label{eq:trace_space}
  \begin{aligned}
    H^{1/2}(\Sk)
    :=\tr\bigl(H^1(\Omega)\bigr),\qquad
    H^{1/2}_0(\Sk)
    :=\tr\bigl(H^1_0(\Omega)\bigr),\qquad
    H^{-1/2}(\Sk)
    :=\trn\bigl(\mathbf{H}(\Div;\Omega)\bigr).
  \end{aligned}
\end{equation}
These spaces are equipped with quotient norms induced by their
respective extension spaces.

On interior facets, the scalar traces of globally conforming
functions agree, whereas the two outward normal traces of a
globally $\mathbf{H}(\Div;\Omega)$-conforming field have opposite
signs. Accordingly, the annihilator of the conforming normal
trace space $\trn(\mathbf{H}(\Div;\Omega))$ in $H^1(\Th)$ is
precisely $H^1_0(\Omega)$. Likewise, the annihilator of
$\tr(H^1_0(\Omega))$ in $\mathbf{H}(\Div;\Th)$ is precisely
$\mathbf{H}(\Div;\Omega)$
~\cite[Theorem~2.3]{carstensen2016breaking}.

For $\widehat w\in H^{1/2}(\Sk)$ and $\lambda\in H^{-1/2}(\Sk)$, the coefficient-weighted trace norms are defined through minimum-energy extensions:
\begin{equation}\label{eq:weighted_trace_norms}
  \begin{aligned}
    \|\widehat{w}\|_{1/2,A,\Sk}
    &:=
    \inf_{\substack{z\in H^1(\Omega)\\
    \tr(z)=\widehat{w}}}
    \big(\|z\|_\Omega^2
    +(A\nabla z,\nabla z)_\Omega\big)^{1/2},\\
    \|\lambda\|_{-1/2,A^{-1},\Sk}
    &:=
    \inf_{\substack{\mathbf{q}\in\mathbf{H}(\Div;\Omega)\\
    \trn(\mathbf{q})=\lambda}}
    \big((A^{-1}\mathbf{q},\mathbf{q})_\Omega
    +\|\Div\mathbf{q}\|_\Omega^2\big)^{1/2}.
  \end{aligned}
\end{equation}
In particular, for $\widehat{w}\in H^{1/2}_0(\Sk)$, the scalar
extension can be taken in $H^1_0(\Omega)$, since its trace
vanishes on the exterior boundary.

The weighted trace norms admit the following dual representations (cf.~\cite[Theorem~2.3]{carstensen2016breaking}):
\begin{equation}\label{eq:weighted_trace_duality}
  \begin{aligned}
    \|\lambda\|_{-1/2,A^{-1},\Sk}
    &=
    \sup_{0\ne v\in H^1(\Th)}
    \frac{|\langle\lambda,v\rangle_{\Sk}|}
    {\|v\|_{1,A,\Th}},\\
    \|\widehat{w}\|_{1/2,A,\Sk}
    &=
    \sup_{0\ne\boldsymbol{\tau}
    \in\mathbf{H}(\Div;\Th)}
    \frac{|\langle\widehat{w},
    \boldsymbol{\tau}\cdot\mathbf{n}\rangle_{\Sk}|}
    {\|\boldsymbol{\tau}\|_{\Div,A^{-1},\Th}}.
  \end{aligned}
\end{equation}

To see the weighted identities, Green's formula and Cauchy--Schwarz bound each supremum by the corresponding minimum-extension norm. The minimum extensions exist by Hilbert space projection. For the scalar minimum extension $z$, testing its energy orthogonality with functions in $H^1_0(K)$ gives $\Div(A\nabla z)=z$ in $K$. The broken test $\boldsymbol\tau=A\nabla z$ therefore attains the scalar trace supremum. For the normal minimum extension $\mathbf q$, testing with compactly supported smooth vector fields in $K$ gives $A^{-1}\mathbf q=\nabla(\Div\mathbf q)$ in distributions. Hence $v=\Div\mathbf q\in H^1(\Th)$ attains the normal trace supremum. In both cases the pairing equals the squared extension norm and the test norm equals the extension norm.

\begin{Rem}
For the broken primal and ultraweak formulations introduced below and their first-derivative volume losses, global $L^\infty$ boundedness and uniform ellipticity of $A$ suffice. The alternative primal estimator in Appendix~\ref{app:face} additionally requires the elementwise divergence of $A\nabla w$ and the normal-flux discrepancy on each element boundary to be square-integrable. For instance, these conditions hold when the material interfaces are fitted to the mesh, $A|_K\in W^{1,\infty}(K;\mathbb R_{\mathrm{sym}}^{d\times d})$, $w|_K\in H^2(K)$ and $\mathbf p|_K\in H^1(K)^d$ for every $K\in\Th$.
\end{Rem}

\subsection{Neural trial representations}\label{sec:network}
We consider a fully connected neural network with shared
hidden layers, a smooth activation function, {and a linear
output layer with separate scalar and vector outputs.} Since the network outputs are smooth functions of the
spatial input, their restrictions to the bounded domain
$\Omega$ belong to $H^1(\Omega)$ and
$\mathbf H(\Div;\Omega)$, respectively. We refer to the
sets of parameterized network outputs as approximation
sets~\cite{petersen2021topological}.

For weak enforcement of Dirichlet conditions, we use the raw scalar output $w_\theta=\widetilde w_\theta$. For exact enforcement of homogeneous Dirichlet conditions, we instead set $w_\theta=B_\Gamma\widetilde w_\theta$, where $B_\Gamma\in W^{1,\infty}(\Omega)$ has zero trace on $\partial\Omega$ and is positive in $\Omega$
~\cite{berg2018unified,sukumar2022exact}. The flux output $\mathbf q_\theta$ is not subject to an essential boundary condition.

For a generic pair $(w,\mathbf p)\in H^1(\Omega)\times\mathbf H(\Div;\Omega)$, the corresponding trial representations for the primal and ultraweak formulations are
\begin{align}
 \mathcal{T}_{\mathrm{P}}(w,\mathbf p)
  &:= (w,\trn(\mathbf p)),
  \label{eq:primal_neural_map}\\
  \mathcal{T}_{\mathrm{U}}(w,\mathbf p)
  &:= (\mathbf p,w,\tr(w),\trn(\mathbf p)).
  \label{eq:ultraweak_neural_map}
\end{align}
These tuples take values in the homogeneous trial spaces defined below whenever $w\in H^1_0(\Omega)$. For weak boundary enforcement we allow nonzero scalar traces and establish reliability in Section~\ref{sec:bc}. The error estimates
apply to every admissible network realization and do
not rely on universal approximation properties of the
neural architecture~\cite{hornik1989multilayer}.
\section{Primal formulation}\label{sec:primal}

\subsection{Variational formulation and stability}\label{sec:primal_variational}
Using the functional setting of Section~\ref{sec:traces}, we define the primal trial and broken test spaces by
\begin{equation}\label{eq:primal_spaces}
  \UP := H^1_0(\Omega) \times H^{-1/2}(\Sk), \qquad \VP := H^1(\Th).
\end{equation}
We introduce the global advection--diffusion--reaction energy norm
\begin{equation}\label{eq:primal_energy_norm}
  \|w\|_E^2 := (A\nabla w, \nabla w)_\Omega + (c_0 w, w)_\Omega, \qquad w \in H^1_0(\Omega).
\end{equation}
Since $c_0 \geq 0$ a.e.\ in $\Omega$ (see Eq.~\eqref{eq:adr_coefficients}) and $A$ is uniformly positive definite, $\|\cdot\|_E$ is equivalent to the $H^1_0(\Omega)$ seminorm. We equip the trial and broken test spaces with the coefficient-weighted norms
\begin{equation}\label{eq:primal_U_norm}
  \|(w, \lambda)\|_{\UP, A}^2 := \|w\|_E^2 + \|\lambda\|_{-1/2, A^{-1}, \Sk}^2, \qquad \|v\|_{\VP, A} := \|v\|_{1, A, \Th}.
\end{equation}
We write $\|\cdot\|_{(\VP,A)'}$ for the dual norm induced by $\|\cdot\|_{\VP,A}$, and use the same convention for the ultraweak formulation.

The broken primal variational formulation of~\eqref{eq:model_problem} reads: find $(u, \lambda) \in \UP$ such that
\begin{equation}\label{eq:primal_formulation}
  b_{\mathrm{P}}((u, \lambda), v) = F_{\mathrm{P}}(v) \qquad \forall\,v \in \VP,
\end{equation}
where the bilinear form $b_{\mathrm{P}} : \UP \times \VP \to \mathbb{R}$ and linear functional $F_{\mathrm{P}} \in \VP'$ are given by
\begin{align}
  b_{\mathrm{P}}((w, \lambda), v) &:= (A\nabla w, \gradT v)_\Omega + (\boldsymbol{b} \cdot \nabla w + c w, v)_\Omega - \langle \lambda, v \rangle_{\Sk}, \label{eq:primal_operator} \\
  F_{\mathrm{P}}(v) &:= (f, v)_\Omega. \label{eq:primal_functional}
\end{align}
The exact trial solution is
$\mathbf{u}_{\mathrm{P}}=(u,\trn(\mathbf{q}^*))$.
Indeed, using
$\Div\mathbf{q}^*=\boldsymbol{b}\cdot\nabla u+cu-f$
in the normal trace identity~\eqref{eq:normal_trace_definition}
yields~\eqref{eq:primal_formulation}. In the Poisson limit ($A = I$, $\boldsymbol{b} = \mathbf{0}$, $c = 0$),~\eqref{eq:primal_operator} reduces to $(\nabla w, \gradT v)_\Omega - \langle \lambda, v \rangle_{\Sk}$, recovering the broken primal DPG formulation of~\cite{DG2013primal}.

\begin{Prop}[Primal stability in coefficient-weighted norms]
\label{prop:primal_stability}
Endowed with the norms~\eqref{eq:primal_U_norm}, the
operator $B_{\mathrm{P}}:\UP\to\VP'$ associated with
$b_{\mathrm{P}}$ is a bounded isomorphism. Specifically,
there exist mesh-independent constants
$\alpha_{\mathrm{P},A},\beta_{\mathrm{P},A}>0$,
depending only on $a_{\min}^{-1}$, $b_\infty$,
$c_\infty$, and $C_P$, such that
\begin{equation}\label{eq:primal_bnb_bounds}
  \beta_{\mathrm{P},A}\|(w,\lambda)\|_{\UP,A}
  \leq
  \|B_{\mathrm{P}}(w,\lambda)\|_{(\VP,A)'}
  \leq
  \alpha_{\mathrm{P},A}\|(w,\lambda)\|_{\UP,A}
  \qquad
  \forall (w,\lambda)\in\UP.
\end{equation}
No parameter-uniform stability as $a_{\min}\to0$
or as the anisotropy ratio grows is claimed.
\end{Prop}
The proof in Appendix~\ref{app:stability} uses the stability transfer result of~\cite[Theorem~3.1]{carstensen2016breaking}.

\subsection{Discrete test spaces and residual estimation}\label{sec:local_approximation_estimates}

Given a fixed nonnegative integer $k$, we define the discrete test space $\VPh=\prod_{K\in\Th}\mathbb P_k(K)$, where
$\mathbb P_k(K)$ denotes the polynomials of total degree at most
$k$. We denote by $\Pi_{\mathrm P}$ the
elementwise $L^2(K)$-orthogonal projection, whose
restriction to each element is denoted by $\pi_K^k$.

For each element $K\in\Th$, let
$\{\psi_{K,i}\}_{i=1}^{N_K}$ be a basis of
$\mathbb P_k(K)$. We define the scalar Gram matrix
associated with the weighted test inner product by
\begin{equation}\label{eq:scalar_gram_matrix}
 (G_K)_{ij}
 :=
 (\psi_{K,j},\psi_{K,i})_K
 +(A\nabla\psi_{K,j},\nabla\psi_{K,i})_K.
\end{equation}
For $v\in\VP$, we set
$e_K:=v|_K-\pi_K^k(v|_K)$. The local projection
estimates in Appendix~\ref{app:proof-0} yield
\begin{equation}\label{eq:volume_projection_bounds}
 \|e_K\|_K
 \le \Cvol\sqrt{\omega_K}\,\|v\|_{1,A,K},
 \qquad
 \|\pi_K^k v\|_{1,A,K}
 \le C_{\Pi,A,K}\|v\|_{1,A,K},
 \qquad
 \omega_K=\min\{1,h_K^2/a_{\min,K}\}.
\end{equation}
Here, $\Cvol$ depends only on the polynomial degree and the
mesh shape-regularity parameter (in fixed dimension), whereas
$C_{\Pi,A,K}$ may additionally depend on the local diffusion contrast. We take $C_{\Pi,A,K}\ge1$ and set $C_{\Pi,A}:=\max_{K\in\Th}C_{\Pi,A,K}$, so that $$\|\Pi_{\mathrm P}v\|_{\VP,A}\le C_{\Pi,A}\|v\|_{\VP,A}. $$

For $\mathbf w \in\UP$, we define the primal residual by  $R_{\mathrm P}(\mathbf w):=
F_{\mathrm P}-B_{\mathrm P}\mathbf w\in\VP'.
$
For an admissible pair
$(w,\mathbf p)\in H^1_0(\Omega)\times\mathbf H(\Div;\Omega)$, its  trial representation is $\mathcal T_{\mathrm P}(w,\mathbf p)\in\UP$.
The normal trace identity gives the following volume
representation:
\begin{equation}\label{eq:primal_first_derivative_residual}
\begin{aligned}
 \langle R_{\mathrm P}(\mathcal T_{\mathrm P}(w,\mathbf p)),v\rangle
 ={}{(r_{\mathrm{eq}},v)_\Omega}+(\mathbf d,\gradT v)_\Omega,
 \qquad v\in\VP,
\end{aligned}
\end{equation}
where $r_{\mathrm{eq}}$ and  $\mathbf d$ are defined in \eqref{eq:residuals}.
Here and below, $\eta_{\mathrm P}(w,\mathbf p)$ and $\mu_{\mathrm P}(w,\mathbf p)$ denote the quantities in~\eqref{eq:eta}--\eqref{eq:mu} evaluated at $\mathcal T_{\mathrm P}(w,\mathbf p)$ using the discrete test space $\VPh$, projection $\Pi_{\mathrm P}$ and weighted test norm $\|\cdot\|_{\VP,A}$.

We next estimate the contribution of the projection
complement to the primal residual. By the $L^2(K)$
orthogonality of $\pi_K^k$,
$$
 (r_{\mathrm{eq}},e_K)_K=((I-\pi_K^k)r_{\mathrm{eq}},e_K)_K.
$$
Moreover, \eqref{eq:volume_projection_bounds} gives
$$
\begin{aligned}
 \|A^{1/2}\nabla e_K\|_K
 &\le \|A^{1/2}\nabla v\|_K
      +\|A^{1/2}\nabla\pi_K^k v\|_K \le (1+C_{\Pi,A,K})\|v\|_{1,A,K}.
\end{aligned}
$$
Consequently, Cauchy--Schwarz yields
\begin{equation}\label{eq:primal_local_complement}
\begin{aligned}
&\big|(r_{\mathrm{eq}},e_K)_K+(\mathbf d,\nabla e_K)_K\big|\\
&\qquad\le
\Big[
\Cvol\sqrt{\omega_K}\|(I-\pi_K^k)r_{\mathrm{eq}}\|_K
+(1+C_{\Pi,A,K})\|A^{-1/2}\mathbf d\|_K
\Big]\|v\|_{1,A,K}.
\end{aligned}
\end{equation}
Since $\Pi_{\mathrm P}$ acts elementwise, summing
\eqref{eq:primal_local_complement} over the mesh and
applying the Cauchy--Schwarz inequality gives
\begin{equation}\label{eq:primal_unresolved_bound}
\begin{aligned}
\mu_{\mathrm P}(w,\mathbf p)
\le &
\Cvol\left(
\sum_{K\in\Th}
\omega_K\|(I-\pi_K^k)r_{\mathrm{eq}}\|_K^2
\right)^{1/2}
+ (1+C_{\Pi,A})\|A^{-1/2}\mathbf d\|_\Omega.
\end{aligned}
\end{equation}

For homogeneous boundary data, the error controlled by the
primal formulation is measured by
\begin{equation}\label{eq:primal_controlled_error}
  \mathcal E_{\mathrm{P},A}(w,\mathbf p)^2
  :=
  \|u-w\|_E^2
  +\|\trn(\mathbf q^*-\mathbf p)\|_{-1/2,A^{-1},\Sk}^2.
\end{equation}
Combining the abstract residual estimate in
Proposition~\ref{prop:abstract_estimator} with
\eqref{eq:primal_unresolved_bound} and the primal
stability result in Proposition~\ref{prop:primal_stability},
we obtain
$$
\begin{aligned}
 \frac{\eta_{\mathrm P}(w,\mathbf p)}{\alpha_{\mathrm P,A}}
 &\le \mathcal E_{\mathrm P,A}(w,\mathbf p)\\
 &\le \frac{1}{\beta_{\mathrm P,A}}\left[
 C_{\Pi,A}\eta_{\mathrm P}(w,\mathbf p)
 +\Cvol\left(\sum_{K\in\Th}\omega_K\|(I-\pi_K^k)r_{\mathrm{eq}}\|_K^2\right)^{1/2}
 +(1+C_{\Pi,A})\|A^{-1/2}\mathbf d\|_\Omega
 \right].
\end{aligned}
$$

The primal error measure does not, however, control the
volume error in the flux. Indeed, take $w=u$ and
$\mathbf p=\mathbf q^*+\mathbf s$, where $\mathbf s$ is a
nonzero smooth vector field supported strictly inside one
element. Then $\mathbf s$ has zero normal trace on every element
boundary. Consequently,
$\mathcal E_{\mathrm{P},A}(u,\mathbf p)=0$ and the
continuous primal residual vanishes, whereas $
\|A^{-1/2}(\mathbf q^*-\mathbf p)\|_K
=\|A^{-1/2}\mathbf s\|_K>0.
$ 
Thus, to control the volume error in the flux, we
retain the full constitutive penalty
$\|A^{-1/2}\mathbf d\|_\Omega^2$ in the training loss.

For smoother trial fields, elementwise integration by parts
leads to an alternative complement estimate involving
one-sided facet terms. Appendix~\ref{app:face} states the
corresponding reliability result and its additional regularity
assumptions. In particular, if $A\nabla w\in\mathbf H(\Div;\Omega)$ in addition to these elementwise regularity assumptions, choosing
$\mathbf p=A\nabla w$ in that construction recovers a coefficient-weighted analogue of the scalar-output specialization in
\cite[Section~4.3]{fuhrer2025posteriori}.

\section{Ultraweak formulation}\label{sec:ultraweak}

\subsection{Variational setting and stability}
Using the spaces and skeleton trace operators of Section~\ref{sec:traces}, we define the ambient ultraweak trial and broken test spaces by
\begin{align}
  \UU &:= L^2(\Omega)^d \times L^2(\Omega) \times H^{1/2}_0(\Sk) \times H^{-1/2}(\Sk), \label{eq:ultraweak_trial_space} \\
  \VU &:= \mathbf{H}(\Div; \Th) \times H^1(\Th), \label{eq:ultraweak_test_space}
\end{align}
equipped with the coefficient-weighted Hilbert norms
\begin{align}
  \|(\mathbf{p}, w, \widehat{w}, \lambda)\|_{\UU, A}^2 &:= \|A^{-1/2}\mathbf{p}\|_\Omega^2 + \|w\|_\Omega^2 + \|\widehat{w}\|_{1/2, A, \Sk}^2 + \|\lambda\|_{-1/2, A^{-1}, \Sk}^2, \label{eq:ultraweak_U_norm} \\
  \|(\boldsymbol{\tau}, v)\|_{\VU, A}^2 &:= \|\boldsymbol{\tau}\|_{\Div, A^{-1}, \Th}^2 + \|v\|_{1, A, \Th}^2. \label{eq:ultraweak_V_norm}
\end{align}
Thus, the vector test component is weighted via $\|A^{-1/2}\boldsymbol{\tau}\|_\Omega$, while the scalar test component is weighted via $\|A^{1/2}\gradT v\|_\Omega$. The resulting product graph norm is additive over the mesh
and separates the vector and scalar test components. In
particular, its evaluation is elementwise local, although
the bilinear form couples the two components through the
trial variables. Employing a full adjoint graph or optimal test norm is another valid strategy—particularly when targeting parameter robustness in strongly convection-dominated regimes~\cite{demkowicz2025dpg}—but it induces a different training objective and requires a separate residual-splitting analysis.

Testing the first-order system~\eqref{eq:first_order_adr} against $(\boldsymbol{\tau}, v) \in \VU$ and integrating the gradient and divergence terms by parts on each element $K \in \Th$ leads to the broken ultraweak formulation: find $\mathbf{u}_{\mathrm{U}} \in \UU$ such that
\begin{equation}\label{eq:ultraweak_formulation}
  b_{\mathrm{U}}(\mathbf{u}_{\mathrm{U}}, (\boldsymbol{\tau}, v)) = F_{\mathrm{U}}(\boldsymbol{\tau}, v) \qquad \forall\,(\boldsymbol{\tau}, v) \in \VU,
\end{equation}
where the bilinear form $b_{\mathrm{U}} : \UU \times \VU \to \mathbb{R}$ and linear functional $F_{\mathrm{U}} \in \VU'$ are defined by
\begin{align}
  b_{\mathrm{U}}\big((\mathbf{p}, w, \widehat{w}, \lambda), (\boldsymbol{\tau}, v)\big) &:= (A^{-1}\mathbf{p}, \boldsymbol{\tau})_\Omega + (w, \divT\boldsymbol{\tau})_\Omega - \langle \widehat{w}, \boldsymbol{\tau} \cdot \mathbf{n} \rangle_{\Sk} \nonumber \\
  &\quad + (\mathbf{p}, \gradT v)_\Omega - \langle \lambda, v \rangle_{\Sk} + (\boldsymbol{b} \cdot A^{-1}\mathbf{p} + c w, v)_\Omega, \label{eq:ultraweak_operator} \\
  F_{\mathrm{U}}(\boldsymbol{\tau}, v) &:= (f, v)_\Omega. \label{eq:ultraweak_functional}
\end{align}
The exact trial solution is $\mathbf{u}_{\mathrm{U}} = (\mathbf{q}^*, u, \tr(u), \trn(\mathbf{q}^*))$. Because the advection term is retained in algebraic flux form $\boldsymbol{b} \cdot A^{-1}\mathbf{p}$, it generates no advective skeleton pairing. In the Poisson limit ($A = I$, $\boldsymbol{b} = \mathbf{0}$, $c = 0$),~\eqref{eq:ultraweak_operator} reduces to the standard broken ultraweak DPG formulation with positive-gradient flux convention~\cite{carstensen2016breaking}.

\begin{Prop}[Ultraweak stability in coefficient-weighted norms]\label{prop:ultraweak_stability}
Endowed with the norms~\eqref{eq:ultraweak_U_norm}--\eqref{eq:ultraweak_V_norm}, the operator $B_{\mathrm{U}} : \UU \to \VU'$ induced by~\eqref{eq:ultraweak_operator} is a boundedly invertible isomorphism. Specifically, there exist mesh-independent constants $\alpha_{\mathrm{U}, A}, \beta_{\mathrm{U}, A} > 0$, depending only on $a_{\min}^{-1}$, $a_{\max}$, $b_\infty$, $c_\infty$, and $C_P$, such that
\begin{equation}\label{eq:ultraweak_bnb_bounds}
  \beta_{\mathrm{U}, A} \|\mathbf{z}\|_{\UU, A} \leq \|B_{\mathrm{U}}\mathbf{z}\|_{(\VU,A)'} \leq \alpha_{\mathrm{U}, A} \|\mathbf{z}\|_{\UU, A} \qquad \forall\,\mathbf{z} \in \UU.
\end{equation}
No parameter-uniform stability as $a_{\min} \to 0$ or as the anisotropy ratio grows is claimed.
\end{Prop}

Appendix~\ref{app:stability} verifies stability of the conforming adjoint system and applies the stability transfer result of~\cite[Theorem~3.1]{carstensen2016breaking}.

\subsection{Discrete test spaces and residual estimation}\label{sec:ultraweak_projection}
For fixed nonnegative integer degrees $\ell,k$, we use the Raviart--Thomas space $\mathbb{RT}_\ell(K)=\mathbb P_\ell(K)^d+\mathbf x\mathbb P_\ell(K)$ and the scalar polynomial space $\mathbb P_k(K)$. The broken discrete test space is
$$
 \VUh=\prod_{K\in\Th}(\mathbb{RT}_\ell(K)\times\mathbb P_k(K)).
$$
For $\boldsymbol\tau\in\mathbf H(\Div;K)$, the local graph-orthogonal projection $P_K^{\Div,A}$ onto $\mathbb{RT}_\ell(K)$ is defined by
\begin{equation}\label{eq:hdiv_projection}
\begin{aligned}
 (A^{-1}P_K^{\Div,A}\boldsymbol\tau,\mathbf z)_K
 + (\Div P_K^{\Div,A}\boldsymbol\tau,\Div\mathbf z)_K
 &= (A^{-1}\boldsymbol\tau,\mathbf z)_K+(\Div\boldsymbol\tau,\Div\mathbf z)_K
 \\[-2pt]
 &\hspace{-2em}\forall\,\mathbf z\in\mathbb{RT}_\ell(K).
\end{aligned}
\end{equation}
We denote by $\Pi_{\mathrm U}$ the projection acting elementwise as $(P_K^{\Div,A}\boldsymbol\tau,\pi_K^k v)$ on $(\boldsymbol\tau,v)\in\VU$. The vector projection is contractive in $\|\cdot\|_{\Div,A^{-1},K}$\finalrev{,} whereas the scalar
projection is bounded in $\|\cdot\|_{1,A,K}$.
Consequently, the product projection is bounded
in $\|\cdot\|_{\VU,A}$ with operator norm at most
$C_{\Pi,A}$.

We define $R_{\mathrm U}(\mathbf w):=F_{\mathrm U}-B_{\mathrm U}\mathbf w\in\VU'$ for $\mathbf w\in\UU$.
Let $(w,\mathbf p)\in H^1_0(\Omega)\times\mathbf H(\Div;\Omega)$ be an admissible pair. Its ultraweak trial representation is
$\mathcal T_{\mathrm U}(w,\mathbf p)\in\UU$. We use the canonical ultraweak equilibrium residual $r_{\mathrm{eq,U}}$ defined in~\eqref{eq:flux_equilibrium_residual}.
Integrating by parts elementwise in~\eqref{eq:ultraweak_operator} and using~\eqref{eq:normal_trace_definition}--\eqref{eq:scalar_trace_definition}, all skeleton pairings cancel because $\mathcal T_{\mathrm U}(w,\mathbf p)$ uses the traces induced by the same globally conforming fields $(w,\mathbf p)$. Consequently,
\begin{equation}\label{eq:ultraweak_residual_decomposition}
 \langle R_{\mathrm U}(\mathcal T_{\mathrm U}(w,\mathbf p)),
 (\boldsymbol\tau,v)\rangle
 =-(A^{-1}\mathbf d,\boldsymbol\tau)_\Omega
 +(r_{\mathrm{eq,U}},v)_\Omega
 \qquad\forall\,(\boldsymbol\tau,v)\in\VU.
\end{equation}
Here and below, $\eta_{\mathrm U}(w,\mathbf p)$ and $\mu_{\mathrm U}(w,\mathbf p)$ denote the quantities in~\eqref{eq:eta}--\eqref{eq:mu} evaluated at $\mathcal T_{\mathrm U}(w,\mathbf p)$ using the discrete test space $\VUh$, projection $\Pi_{\mathrm U}$ and weighted test norm $\|\cdot\|_{\VU,A}$. {For the local constitutive residual $\boldsymbol\tau\mapsto -(A^{-1}\mathbf d,\boldsymbol\tau)_K$, the Cauchy--Schwarz inequality gives the upper bound $\|A^{-1/2}\mathbf d\|_K$ for its dual norm with respect to $\|\cdot\|_{\Div,A^{-1},K}$.}

For $\mathbf s\in L^2(K)^d$, define the following computable graph-distance bound for the unresolved constitutive residual:
\begin{equation}\label{eq:ultraweak_graph_distance}
  \delta_{A,\ell,K}(\mathbf{s})^2
  := \min_{\mathbf{z}_h \in \mathbb{RT}_\ell(K)}
  \left(
    \|A^{-1/2}(A\mathbf{s} - \mathbf{z}_h)\|_K^2
    + \|\Div\mathbf{z}_h\|_K^2
  \right).
\end{equation}

By Lemma~\ref{lem:ultraweak_graph_complement} in Appendix~\ref{app:proof-1}, the quantity $\delta_{A,\ell,K}(\mathbf s)$ bounds the dual norm of the functional $(\mathbf s,(I-P_K^{\Div,A})\,\cdot)_K$ in the local vector test norm. The scalar remainder gains the weight $\omega_K$ from an $H^1(K)$ approximation estimate. In the vector graph norm, only the divergence of a test field is controlled alongside its weighted $L^2(K)$ norm. Divergence-free test fields may vary throughout an element, so this argument supplies no factor $h_K$ for the constitutive remainder. 
The resulting computable complement is
\begin{equation}\label{eq:ultraweak_rho_three_outputs}
 \rho_{\mathrm{U},A}^{\sharp}(w,\mathbf p)^2
 :=\sum_{K\in\Th}\left[
 \delta_{A,\ell,K}\big((A^{-1}\mathbf d)|_K\big)^2
 +\omega_K\|(I-\pi_K^k)r_{\mathrm{eq,U}}|_K\|_K^2
 \right].
\end{equation}

For a homogeneous admissible pair, the controlled ultraweak error norm is given by
\begin{equation}\label{eq:ultraweak_controlled_error}
  \mathcal{E}_{\mathrm{U}, A}(w, \mathbf{p})^2 := \|A^{-1/2}(\mathbf{q}^* - \mathbf{p})\|_\Omega^2 + \|u - w\|_\Omega^2 + \|\tr(u - w)\|_{1/2, A, \Sk}^2 + \|\trn(\mathbf{q}^* - \mathbf{p})\|_{-1/2, A^{-1}, \Sk}^2.
\end{equation}

\begin{theorem}[Ultraweak reliability]\label{thm:ultraweak_estimator}
Under the model and mesh assumptions of Section~\ref{sec:model_problem}, every admissible pair $(w, \mathbf{p}) \in H^1_0(\Omega) \times \mathbf{H}(\Div; \Omega)$ satisfies
\begin{align}
  \mu_{\mathrm{U}}(w, \mathbf{p}) &\leq C_{\rho, \mathrm{U}} \, \rho_{\mathrm{U}, A}^{\sharp}(w, \mathbf{p}), \qquad C_{\rho, \mathrm{U}} := \max\{1, \Cvol\}, \label{eq:ultraweak_mu_rho_bound} \\
  \frac{\eta_{\mathrm{U}}(w, \mathbf{p})}{\alpha_{\mathrm{U}, A}} &\leq \mathcal{E}_{\mathrm{U}, A}(w, \mathbf{p}) \leq \frac{C_{\Pi, A} \eta_{\mathrm{U}}(w, \mathbf{p}) + C_{\rho, \mathrm{U}} \rho_{\mathrm{U}, A}^{\sharp}(w, \mathbf{p})}{\beta_{\mathrm{U}, A}}, \label{eq:ultraweak_a_posteriori_estimator}
\end{align}
\end{theorem}

The two terms in the complement bound act on the vector and scalar test components, respectively. Appendix~\ref{app:proof-1} provides the proof.

\subsection{Elimination of the vector Riesz solve}\label{sec:ultraweak_implementation}

Let $\eta_{\mathrm U,\mathrm{con},K}$ and
$\eta_{\mathrm U,\mathrm{eq},K}$ denote the discrete dual norms on $K$ of the constitutive and equilibrium residuals, respectively, computed on $\mathbb{RT}_\ell(K)$ with the norm $\|\cdot\|_{\Div,A^{-1},K}$ and on $\mathbb P_k(K)$ with the norm $\|\cdot\|_{1,A,K}$. Since the vector and scalar test blocks are orthogonal,
$$
 \eta_{\mathrm U}(w,\mathbf p)^2
 =\sum_{K\in\Th}(\eta_{\mathrm U,\mathrm{con},K}^2+\eta_{\mathrm U,\mathrm{eq},K}^2).
$$
In~\eqref{eq:ultraweak_graph_distance}, take $\mathbf s=(A^{-1}\mathbf d)|_K$. The minimizer $\mathbf z_h$ satisfies the local Riesz equation with right-hand side $(A^{-1}\mathbf d,\cdot)_K$, as follows by differentiating the quadratic objective. Thus its squared graph norm equals $\eta_{\mathrm U,\mathrm{con},K}^2$ (the sign in~\eqref{eq:ultraweak_residual_decomposition} does not affect the norm). Expanding the objective at the minimizer and using the Riesz equation yields
\begin{equation}\label{eq:ultraweak_constitutive_split}
 \eta_{\mathrm U,\mathrm{con},K}^2
 +\delta_{A,\ell,K}\big((A^{-1}\mathbf d)|_K\big)^2
 =\|A^{-1/2}\mathbf d\|_K^2.
\end{equation}

This identity combines the discrete residual with the computable graph-distance bound, not with the exact unresolved dual residual. The latter is bounded by the graph distance through Lemma~\ref{lem:ultraweak_graph_complement}. {Consequently, when the squared resolved constitutive residual and the squared graph-distance bound enter the augmented loss with equal unit weights, their sum reduces exactly to
$\|A^{-1/2}\mathbf d\|_K^2$.} Thus, the augmented ultraweak objective, defined by
$\mathcal L_{\mathrm{aug,U}}(w,\mathbf p):=\eta_{\mathrm U}(w,\mathbf p)^2+\rho_{\mathrm U,A}^{\sharp}(w,\mathbf p)^2$,
can be evaluated as
\begin{equation}\label{eq:simplified-training}
\mathcal L_{\mathrm{aug,U}}(w,\mathbf p)
 =
 \|A^{-1/2}\mathbf d\|_\Omega^2
 +\sum_{K\in\Th}\left[
 \eta_{\mathrm U,\mathrm{eq},K}^2
 +\omega_K\|(I-\pi_K^k)r_{\mathrm{eq,U}}\|_K^2
 \right].
\end{equation}

For a neural pair with zero scalar trace, this canonical objective can be evaluated at $(w_\theta,\mathbf q_\theta)$. Section~\ref{sec:objectives} introduces the implemented loss based on $r_{\mathrm{eq}}$. In~\eqref{eq:simplified-training}, $\eta_{\mathrm U,\mathrm{eq},K}$ is computed using the
scalar Gram matrix $G_K$ and the moments
$(r_{\mathrm{eq,U}},\psi_{K,i})_K$. For a fixed mesh and scalar
test space, the reduced objective and its parameter gradient
can therefore be evaluated without assembling or solving the
vector Riesz systems, regardless of the vector polynomial
{degree $\ell$. With unequal weights on the two contributions on the left-hand side of~\eqref{eq:ultraweak_constitutive_split}, the constitutive contribution generally retains a term involving $\eta_{\mathrm U,\mathrm{con},K}^2$, which requires the vector Riesz solve.} The combined constitutive contribution can be used directly for marking, whereas separating its resolved and unresolved contributions requires the vector block. If all terms are assembled with the same quadrature rule and the discrete Gram matrix is positive definite, the identity holds for the quadrature-based quantities up to roundoff. This does not establish accuracy relative to the exactly integrated loss.

\section{Discrete Training Objectives}\label{sec:comparison}
{The two formulations lead to different discrete representations of the equilibrium residual, while sharing the same constitutive defect and scalar test norm. In this section, we first describe how boundary conditions are weakly enforced. We then compare the resulting training objectives, quantify their difference in terms of the constitutive defect $\mathbf d$ defined in \eqref{eq:residuals}, and relate the implemented ultraweak loss to the canonical objective underlying the reliability
estimate.}
\subsection{Weak enforcement of Dirichlet conditions}\label{sec:boundary-penalty}

For the homogeneous Dirichlet problem~\eqref{eq:model_problem}, define the boundary discrepancy by $r_\Gamma:=\gamma_\Gamma w$, where $\gamma_\Gamma:H^1(\Omega)\to H^{1/2}(\Gamma)$ denotes the Dirichlet trace. We use the minimum-extension norm of the Dirichlet trace,
\begin{equation}\label{eq:boundary_discrepancy}
  \|r_\Gamma\|_{1/2,\Gamma}
  := \inf_{\substack{z \in H^1(\Omega)\\
  \gamma_\Gamma z = r_\Gamma}}
  \|z\|_{H^1(\Omega)}.
\end{equation}
Assuming $r_\Gamma\in H^1(\Gamma)$, denote its facetwise tangential gradient by $\nabla_\Gamma r_\Gamma$. For $F\in\mathcal F_\Gamma$, set $h_F=\operatorname{diam}(F)$, and fix a nonnegative integer boundary polynomial degree $m$. Let $\pi_F^m$ be the $L^2(F)$-orthogonal projection onto $\mathbb P_m(F)$, applied componentwise to tangential vector fields. Following~\cite[Remark~11]{fuhrer2025posteriori}, the loss for weak boundary enforcement adds the local boundary term
$$
 \kappa_\Gamma(w)^2=\sum_{F\in\mathcal F_\Gamma}\left(h_F^{-1}\|r_\Gamma\|_F^2+h_F\|(I-\pi_F^m)\nabla_\Gamma r_\Gamma\|_F^2\right).
$$
For exact enforcement of the homogeneous Dirichlet condition, we set $\kappa_\Gamma(w)=0$.

Let $\mathcal F_\Gamma$ be induced by conforming, uniformly shape-regular simplicial refinements of a fixed initial triangulation with locally comparable boundary patches. In $d=3$, assume in addition that the boundary patches belong to a finite family of shapes up to rescaling, as in newest-vertex bisection~\cite[Proposition~8 and Corollary~9]{aurada2013projection}.
\begin{Prop}[Localizable boundary reliability bound]\label{prop:boundary_upper}
Under the foregoing mesh assumptions, for any $w\in H^1(\Omega)$ with $r_\Gamma=\gamma_\Gamma w\in H^1(\Gamma)$,
\begin{equation}\label{eq:boundary_upper}
 \|r_\Gamma\|_{1/2,\Gamma}\le C_\Gamma\kappa_\Gamma(w),
\end{equation}
where $C_\Gamma$ is independent of refinement.
\end{Prop}

The proof of Proposition~\ref{prop:boundary_upper} is given in Appendix~\ref{sec:weak_boundary_upper}.

\subsection{{Comparison of primal and ultraweak losses}}\label{sec:objectives}

For a consistent comparison of the two formulations, the implemented ultraweak loss uses the same equilibrium residual $r_{\mathrm{eq}}$ as the primal loss, {defined in~\eqref{eq:residuals}, instead of the canonical ultraweak equilibrium residual $r_{\mathrm{eq,U}}$.} We then establish a bound relating the implemented loss to the canonical ultraweak objective, thereby transferring the corresponding reliability estimate.

{Let $(w,\mathbf p)=(w_\theta,\mathbf q_\theta)\in H^1(\Omega)\times\mathbf H(\Div;\Omega)$ be a neural network realization as in Section~\ref{sec:network}.} For nonzero boundary traces, the expression on the right-hand side of~\eqref{eq:simplified-training} also defines a canonical ultraweak objective $\mathcal L_{\mathrm{aug,U}}(w,\mathbf p)$ as an interior loss.
The two resolved scalar residual moment vectors are
\begin{align}
 (\boldsymbol m_{\mathrm U,K})_i
   &=(r_{\mathrm{eq}},\psi_{K,i})_K,
 \\
 (\boldsymbol m_{\mathrm P,K})_i
   &=(r_{\mathrm{eq}},\psi_{K,i})_K
     +(\mathbf d,\nabla\psi_{K,i})_K.
 \label{eq:implemented-moments}
\end{align}
For $w\in H^1_0(\Omega)$, the primal volume representation~\eqref{eq:primal_first_derivative_residual} and the Gram representation~\eqref{eq:local_eta} give
$$
 \eta_{\mathrm P}(w,\mathbf p)^2=\sum_{K\in\Th}\boldsymbol m_{\mathrm P,K}^{\mathsf T}G_K^{-1}\boldsymbol m_{\mathrm P,K}.
$$
The ultraweak moments provide the analogous Gram
representation of the scalar contribution associated
with the implemented residual $r_{\mathrm{eq}}$.
For weak boundary enforcement we use the same moment vectors in the interior loss without requiring $w$ to have zero trace.

With $\omega_K$ as defined in
\eqref{eq:volume_projection_bounds}, the implemented losses 
for training and marking are
\begin{equation}\label{eq:implemented-loss}
 \mathcal J_J(w,\mathbf p)
 =\sum_{K\in\Th}\left[
 \boldsymbol m_{J,K}^{\mathsf T}G_K^{-1}
 \boldsymbol m_{J,K}
 +\omega_K\|(I-\pi_K^k)r_{\mathrm{eq}}\|_K^2
 +\|A^{-1/2}\mathbf d\|_K^2
 \right]
 +\kappa_\Gamma(w)^2,
 \qquad J\in\{\mathrm P,\mathrm U\}.
\end{equation}

Both interior objectives evaluate the same first
derivatives, namely $\nabla w$ and $\Div\mathbf p$.
The primal moments additionally involve the elementwise inner products $(\mathbf d,\nabla\psi_{K,i})_K$.
{In contrast, substituting $\mathbf p=A\nabla w$ into $r_{\mathrm{eq}}$ requires evaluating $\Div(A\nabla w)$, which involves second spatial derivatives of $w$ and, for variable coefficients, additional derivatives or interface contributions from $A$.}

The implemented losses share the constitutive penalty
characteristic of first-order least-squares methods
\cite{cai2020deep,duquesalazar2026robust}. Their
equilibrium contributions consist of polynomial
moments measured in the local dual norm, together
with a weighted bound for the unresolved residual.

{For comparison, a first-order least-squares loss using the same equilibrium residual, constitutive penalty and boundary term contains $\|r_{\mathrm{eq}}\|_\Omega^2$ in place of the two scalar residual terms. Since $\|v_h\|_{1,A,K}\geq\|v_h\|_K$ for $v_h\in\mathbb P_k(K)$, the squared resolved scalar contribution of the implemented ultraweak loss on $K$ is bounded by $\|\pi_K^k r_{\mathrm{eq}}\|_K^2$.} Also, $\omega_K\leq1$. Orthogonality of $\pi_K^k$ therefore gives
$$
 \mathcal J_{\mathrm U}(w,\mathbf p)\leq
 \|r_{\mathrm{eq}}\|_\Omega^2+
 \|A^{-1/2}\mathbf d\|_\Omega^2+\kappa_\Gamma(w)^2.
$$
The variational loss thus weights the equilibrium residual through the local test norm and projection remainder rather than uniformly in $L^2(\Omega)$. This comparison does not establish superior training performance.

At a common field, the difference of the two moment vectors satisfies
$$
 \big[(\boldsymbol m_{\mathrm P,K}-\boldsymbol m_{\mathrm U,K})^{\mathsf T} G_K^{-1}
 (\boldsymbol m_{\mathrm P,K}-\boldsymbol m_{\mathrm U,K})\big]^{1/2}
 \le \|A^{-1/2}\mathbf d\|_K
$$
by Cauchy--Schwarz and the gradient term in the scalar test norm. Applying the reverse triangle inequality
in the product of the loss blocks gives
\begin{equation}\label{eq:loss_comparison}
 \left|\left(\mathcal J_{\mathrm P}(w,\mathbf p)\right)^{1/2}
       -\left(\mathcal J_{\mathrm U}(w,\mathbf p)\right)^{1/2}\right|
 \le \|A^{-1/2}\mathbf d\|_\Omega.
\end{equation}
Thus, the two losses coincide at constitutively
compatible fields. Since each contains the full
squared constitutive defect, their square roots are
within a factor of two for any common field. This
comparison concerns objective values and does not
imply an ordering of the errors obtained after a
finite optimization budget.

For $\boldsymbol b=0$, the interior part of $\mathcal J_{\mathrm U}$ coincides with the canonical ultraweak objective $\mathcal{L}_{\mathrm{aug,U}}$ in~\eqref{eq:simplified-training}; otherwise, the difference must be accounted for.
By~\eqref{eq:flux_equilibrium_residual}, the difference between the equilibrium residuals is $\boldsymbol b\cdot A^{-1}\mathbf d$. As in the preceding comparison with least squares, the sum over the elements of the squared discrete scalar dual norms and the weighted squared projection remainders of this difference is bounded by $\|\boldsymbol b\cdot A^{-1}\mathbf d\|_\Omega^2$. The triangle inequality for the interior loss blocks and $\|A^{-1/2}\mathbf d\|_\Omega\le\left(\mathcal J_{\mathrm U}(w,\mathbf p)\right)^{1/2}$ therefore give
\begin{equation}\label{eq:advection_loss_comparison}
 \left(\mathcal L_{\mathrm{aug,U}}(w,\mathbf p)\right)^{1/2}
 \le
\left(1+\|A^{-1/2}\boldsymbol b\|_{L^\infty(\Omega)}\right)
 \left(\mathcal J_{\mathrm U}(w,\mathbf p)\right)^{1/2}.
\end{equation}
Thus, reliability of the canonical ultraweak
objective transfers to the implemented loss with
a coefficient-dependent constant.

{For $A=\varepsilon I$, the coefficient factor in~\eqref{eq:advection_loss_comparison} is $1+\varepsilon^{-1/2}\|\boldsymbol b\|_{L^\infty(\Omega)}$, independently of the polynomial test degree.} Convection-robust DPG estimates such as~\cite{demkowiczHeuer2013robust} use different test norms, requiring a separate residual-splitting analysis.

\section{Reliability of the training losses}\label{sec:bc}\label{sec:weak_boundary_reliability}

For both exact and weak enforcement of the Dirichlet condition, we use the error measure
$$
 \mathcal E_{\mathrm P,A}^{+}(w,\mathbf p)^2
 :=\|u-w\|_{1,A,\Omega}^2
 +\|\trn(\mathbf q^*-\mathbf p)\|_{-1/2,A^{-1},\Sk}^2.
$$
For ultraweak, we denote by $\mathcal E_{\mathrm U,A}^{+}$ the expression~\eqref{eq:ultraweak_controlled_error} extended to $w\in H^1(\Omega)$, with the scalar trace in $H^{1/2}(\Sk)$. To reduce the analysis to the zero-trace case, we use the lifting $(z,A\nabla z)$, where $z\in H^1(\Omega)$ solves the homogeneous diffusion--advection--reaction equation, i.e., $a(z,v)=0$ for all $v\in H^1_0(\Omega)$, with $\gamma_\Gamma z=r_\Gamma$.

\begin{Coro}[Reliability of the implemented losses]\label{cor:implemented}
Assume the coefficient and mesh hypotheses of Sections~\ref{sec:model_problem}--\ref{sec:ultraweak}, fixed test degrees, and exact integration. Let $(w,\mathbf p)\in H^1(\Omega)\times\mathbf H(\Div;\Omega)$, with the corresponding induced traces. For exact enforcement, assume $w\in H^1_0(\Omega)$. For weak enforcement, assume additionally that the boundary discrepancy $r_\Gamma=\gamma_\Gamma w$ belongs to $H^1(\Gamma)$ and that the boundary-mesh hypotheses of Proposition~\ref{prop:boundary_upper} hold. Then the losses~\eqref{eq:implemented-loss} satisfy
$$
 \mathcal{E}_{\mathrm P,A}^{+}(w,\mathbf p)\le C_{\mathrm{rel,P}}\left(\mathcal J_{\mathrm P}(w,\mathbf p)\right)^{1/2},\qquad
 \mathcal{E}_{\mathrm U,A}^{+}(w,\mathbf p)\le C_{\mathrm{rel,U}}\left(\mathcal J_{\mathrm U}(w,\mathbf p)\right)^{1/2} .
$$
The constants $C_{\mathrm{rel,P}}$ and $C_{\mathrm{rel,U}}$ are independent of mesh size and may depend on the coefficients, the domain, the fixed test degrees and the mesh regularity assumptions.
\end{Coro}

The proof in Appendix~\ref{app:boundary-proof} combines the lifting bound with the volume estimate for primal and the coefficient-dependent change of equilibrium residual for ultraweak. Two consequences connect this result to the volume errors reported below. Since $\|A^{-1/2}\mathbf d\|_\Omega\le\left(\mathcal J_J(w,\mathbf p)\right)^{1/2}$ for either loss, the constitutive relation gives
\begin{align*}
 \|A^{-1/2}(\mathbf q^*-\mathbf p)\|_\Omega
    &\le (C_{\mathrm{rel,P}}+1)\left(\mathcal J_{\mathrm P}(w,\mathbf p)\right)^{1/2},\\
 \|A^{1/2}\nabla(u-w)\|_\Omega
    &\le (C_{\mathrm{rel,U}}+1)\left(\mathcal J_{\mathrm U}(w,\mathbf p)\right)^{1/2} .
\end{align*}

The full loss is not, in general, efficient with respect to the controlled error norms for arbitrary admissible fields. For example, for Poisson take $f=0$, $w=u=0$ and $\mathbf p_n=n^{-1/2}\chi\sin(nx_1)\mathbf e_1$, with a nonzero smooth function $\chi$ compactly supported in the interior of a fixed cell and $\mathbf e_1$ the first coordinate vector. The volume-flux error tends to zero and the skeleton trace vanishes, whereas $\|\Div\mathbf p_n\|_K$ grows without bound. Its projection onto the fixed polynomial test space tends to zero by integration by parts. Thus the weighted unresolved equilibrium term in~\eqref{eq:implemented-loss} grows without bound on this mesh. Reliability of the full loss does not imply a uniform reverse bound in the controlled norms.

The boundary contribution is essential: adding a homogeneous PDE lifting to the exact solution changes the boundary trace while leaving the interior residuals zero.

\section{Numerical experiments}\label{sec:numerics}
For simplicity, we restrict our numerical experiments to the two-dimensional setting, with $\Omega=(0,1)^2$. {For each of the primal and ultraweak formulations, a single neural network with three outputs approximates the scalar field and the two flux components.} In the first three subsections we compare them with a one-output reference. {We investigate the effect of approximating the diffusive flux independently and of refining the test mesh within a fixed computational budget.} All scalar test spaces are $\mathbb P_1(K)$. The reference method of~\cite[Sec.~4.3]{fuhrer2025posteriori} learns one scalar $w$ and uses $\widehat{\mathbf q}=A\nabla w$. Its scalar tests use the unweighted broken $H^1$ Gram matrix and moments of $f+\Div(A\nabla w)-\boldsymbol b\cdot\nabla w-cw$ on each cell. The unresolved term is
$$
 \sum_{K\in\Th}h_K^2\|(I-\pi_K^1)(f+\Div(A\nabla w)-\boldsymbol b\cdot\nabla w-cw)\|_K^2.
$$ With weak enforcement of Dirichlet conditions it adds the same boundary contribution $\kappa_\Gamma(w)^2$ with $m=0$ as primal and ultraweak. The latter two use~\eqref{eq:implemented-loss} with independent flux $\widehat{\mathbf q}=\mathbf p$. {For each method, the local marking indicator is the cell contribution to its full loss, including the boundary terms of the exterior facets belonging to that cell when the Dirichlet condition is imposed weakly.} Each network has five hidden layers of width 25 with $\tanh$ activations and a linear output layer. {In the first three subsections, for each seed (1234, 2026 and 31415) the hidden weights and scalar output agree at initialization across all three methods.} The primal and ultraweak flux outputs also start identically.

{We report relative errors in $\|u-w\|_\Omega$, $\|A^{1/2}\nabla(u-w)\|_\Omega$, and $\|A^{-1/2}(\mathbf q^*-\widehat{\mathbf q})\|_\Omega$}, normalized by the corresponding exact-field norm. All percentages use independently integrated manufactured solutions. The timed experiments use process CPU seconds on an Apple M3 laptop with one PyTorch thread and one MPI rank per run. Seeds measure initialization sensitivity. We timed one trajectory per seed, method and schedule. Repeat-to-repeat timing variability was not measured. {The relative-error tables report componentwise medians of the three matched seeds, not arithmetic means or individual runs. The equal gradient and volume-flux errors for the one-output reference are a consequence of $\widehat{\mathbf q}=A\nabla w$. The prescribed update and CPU budgets are comparison budgets, not convergence criteria.}

\subsection{{Smooth Poisson and diffusion--advection--reaction problems}}
The smooth tests measure the accuracy of the two learned fields under a common update budget. For a smooth coefficient and solution, differentiating the scalar already gives a natural flux approximation, so one output is a reference for this verification. On the unit square take $u=\sin(\pi x)\sin(\pi y)$, $\mathbf q^*=A\nabla u$ and the corresponding manufactured $f$. Poisson uses $A=I$, $\boldsymbol b=0$, $c=0$ and weak homogeneous Dirichlet data. The smooth advection--diffusion--reaction (ADR) test uses
$A_{11}=2+x$, $A_{22}=1+y$, $A_{12}=A_{21}=1/4$,
$\boldsymbol b=(1+y,1-x)$ and $c=1$. {For the primal and ultraweak losses on smooth ADR} we use the common lower spectral bound $(6-\sqrt5)/4$ in $\omega_K$. {For the smooth ADR test, the homogeneous Dirichlet condition is imposed exactly by multiplying only the scalar output by $x(1-x)y(1-y)$.} Each method receives 10,000 full-batch Adam updates~\cite{kingma2014adam} at learning rate $5\times10^{-4}$ on 128 fixed triangles. {Every 100 updates we sample the training loss evaluated using quadrature of degree 10.} {Table~\ref{tab:smooth-summary} uses the checkpoint with the lowest sampled loss for each run { (without selecting on the exact-solution error)}. Recomputing the relative errors with quadrature degrees 18 and 30 produced differences below $0.000002$ percentage points for every reported field and selected checkpoint.} \SmoothFinding{}
\input{numbers/smooth-summary}

{To assess the magnitude of the training losses relative to the approximation error, at the same selected checkpoints we divide $\sqrt{\mathcal J_J(w,\mathbf p)}$ by
$$
 \big(\|A^{1/2}\nabla(u-w)\|_\Omega^2+
       \|A^{-1/2}(\mathbf q^*-\mathbf p)\|_\Omega^2\big)^{1/2}.
$$
Using the recorded loss with quadrature of degree 10 and independently integrated errors with quadrature of degree 18, these ratios range over the three seeds as follows: \input{numbers/smooth-loss-ranges} The loss magnitudes are comparable to the combined volume error in these tests. These empirical ratios are not effectivity indices for the full error norms, which also involve traces, nor do they incorporate the stability constants in Corollary~\ref{cor:implemented}.}
\subsection{Outflow layer on an initially unresolved mesh}\label{sec:random-layer} 
{We solve $-\varepsilon\Delta u+\partial_xu=f$ with $\varepsilon=0.01$ and $u=xy(1-y)[1-\exp((x-1)/\varepsilon)]$. The initial mesh has 32 triangles and horizontal spacing $0.25=25\varepsilon$, so it does not resolve the outflow layer. Boundary data are imposed weakly.}

{For each method and seed, we first train on the initial mesh for at least 120 CPU seconds. {After this minimum CPU time, we sample the full loss approximately every 200 internal iterations of limited-memory BFGS (L-BFGS) and track its running minimum. We declare a plateau when that minimum improves by at most $5\%$ in each of two consecutive windows of approximately 400 iterations.} At the first plateau, we duplicate the network weights: one branch continues on the fixed mesh, while the other refines by D\"orfler bulk marking~\cite{dorfler1996convergent}, selecting cells that account for at least half of the summed local indicator. The reliability estimate applies to the global sum; its cell contributions are used only as a refinement heuristic. {Refinement changes the loss functional without enlarging the neural trial class. Consequently, loss values on successive test meshes need not be directly comparable; the plateau test is applied on the current mesh.} Subsequent plateaus may trigger further refinement, subject to a maximum of three passes and 256 cells. Both branches restart L-BFGS every 200 internal iterations and share the entire trajectory preceding the split. All setup, training, diagnostics, and refinement costs are charged to the corresponding 540-second CPU budget, and we score the last field saved within that budget. {The two continuations are matched within each method and seed, not across methods: the first split occurred at 193--202 seconds for one output and at 375--512 seconds for the learned-flux methods. {A closure evaluation computes the loss and its gradient with respect to the network parameters. After the split, the adaptive branches completed} 33--42\%, 50--56\% and 48--57\% of the closure evaluations of their fixed counterparts for one output, primal and ultraweak, respectively.}}

{To resolve the layer during integration without changing the test space, the quadrature is partitioned at distances $2\varepsilon$, $8\varepsilon$, and $32\varepsilon$ from the outflow. Volume quadrature uses degrees 20 and 28 for training and marking, respectively. On facets of cells in the graded region $x>1-32\varepsilon$, the corresponding degrees are 64 and 76; elsewhere they are 20 and 28. The archived implementation also factors an unused Raviart--Thomas Gram block. This cost is included in the reported timings, although evaluation of the full loss and its marking contributions requires only the scalar Gram blocks.}

At nine CPU minutes, refinement reduced the scalar, gradient and volume-flux errors for primal and ultraweak in every paired seed. Five of these six learned-flux runs took one refinement pass and the sixth took two. From the split checkpoint to the fixed endpoint the volume-flux error changed by less than $0.003$ percentage points in each of those six runs. Relative to fixed continuation, refinement reduced that error by \PrimalLayerRange{} for primal and \UltraweakLayerRange{} for ultraweak.

\begin{figure}[h!]\centering\includegraphics[width=.95\linewidth]{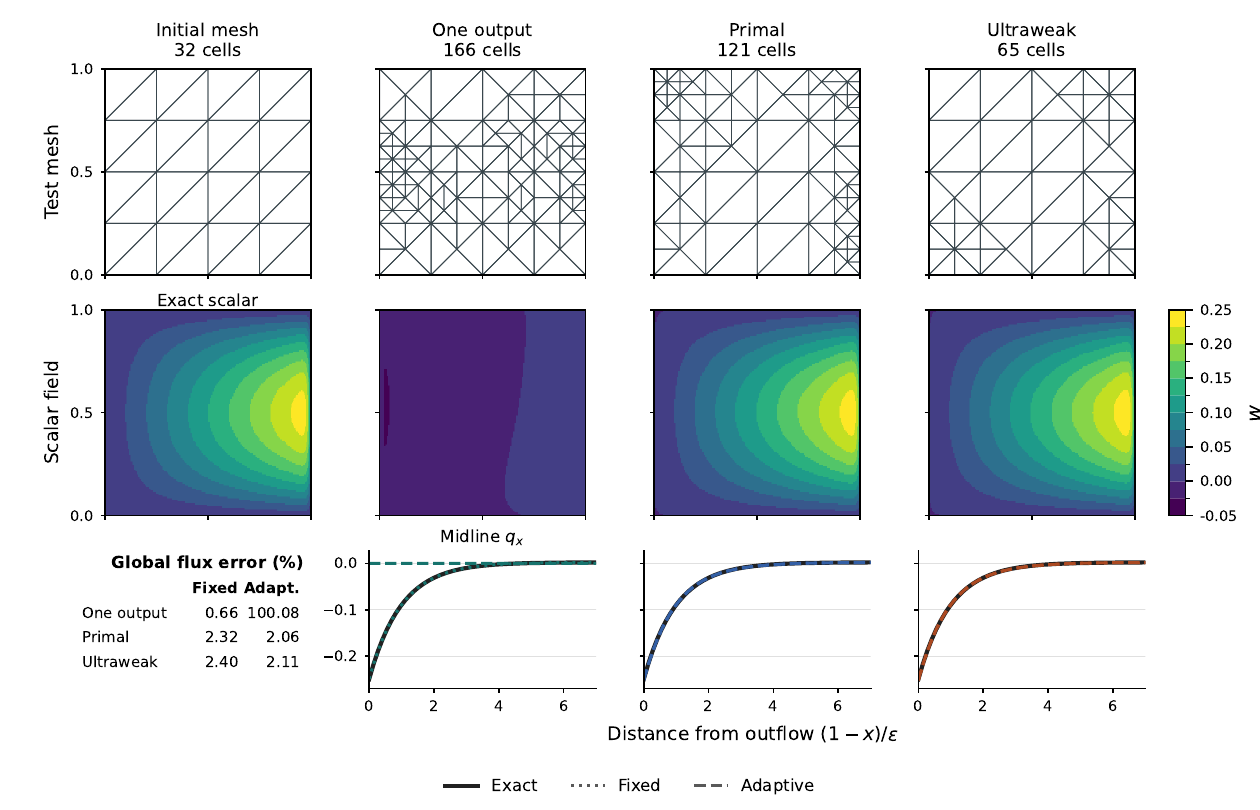}
\caption{Outflow layer, seed 31415. The top row gives the starting and final adaptive meshes. The middle row compares the exact scalar with the three adaptive predictions on a common scale from $-0.05$ to $0.25$ in steps of $0.025$. At bottom left, global relative volume-flux errors (\%) refer to this seed. The curves show the signed horizontal flux along $y=1/2$ as a function of distance from the outflow. Table~\ref{tab:layer-summary} summarizes all three seeds at the same budget.}\label{fig:random-layer}
\par\medskip
\input{numbers/layer-summary}
\end{figure}

For the one-output run in Figure~\ref{fig:random-layer}, the volume-flux error was \ShownSplitFlux{} at the split (\ShownSplitTime{} CPU seconds). Fixed continuation recovered the layer and reached \ShownFixed{}, while the adaptive endpoint had \ShownAdaptive{} error. The corresponding three-seed medians are $1.14\%$ and $99.54\%$ in Table~\ref{tab:layer-summary}. One output gave the lowest fixed-mesh flux error in two seeds and reached $99.63\%$ in the third.

\subsection{Flux transmission across a fitted material interface}\label{sec:num-interface}
On $\Omega=(0,1)^2$ take $\boldsymbol b=0$ and $c=0$. {Across $\Sigma=\{1/2\}\times(0,1)$} the tensor changes from $A_-=I$ to $A_+=\operatorname{diag}(5,1)$. The solution is $u=U(x)\sin(\pi y)$, {with $U(x)=U_-(x)=-12x^2+8x$ for $x\le1/2$ and $U(x)=U_+(x)=(U_-(x)+4)/5$ for $x>1/2$. The two expressions agree at $x=1/2$.} At $x=1/2$ the left and right limits of $\partial_x u$ are $-4\sin(\pi y)$ and $-\tfrac45\sin(\pi y)$, respectively. Multiplication by the corresponding diffusion coefficients gives the same horizontal flux $q_\Sigma=-4\sin(\pi y)$ on both sides. The tangential flux is also continuous in this example. {Since $\boldsymbol b=0$, we have $r_{\mathrm{eq,U}}=r_{\mathrm{eq}}$.} All methods impose the scalar boundary data exactly. The one-output comparator extends the scalar loss cellwise and omits the normal-flux jump across the interface. Its derived flux generally fails the global $\mathbf H(\Div;\Omega)$ assumption of the one-output estimate in~\cite[Section~4.3]{fuhrer2025posteriori}. {For a scalar field $w$ that is smooth across $\Sigma$, set $d_\Sigma=\partial_x w|_\Sigma$. Its derived rightward flux traces from the two materials are then $d_\Sigma$ and $5d_\Sigma$. Define their relative errors by
$$
 e_-:=\frac{\|d_\Sigma-q_\Sigma\|_\Sigma}{\|q_\Sigma\|_\Sigma},
 \qquad
 e_+:=\frac{\|5d_\Sigma-q_\Sigma\|_\Sigma}{\|q_\Sigma\|_\Sigma}.
$$
The identity $5(d_\Sigma-q_\Sigma)-(5d_\Sigma-q_\Sigma)=-4q_\Sigma$ and the triangle inequality give $5e_-+e_+\geq4$. Consequently, $\max\{e_-,e_+\}\geq2/3$. By contrast, the smooth independent flux output has a single horizontal trace across $\Sigma$ by construction, and its accuracy is assessed against the common physical value $q_\Sigma$.}

All methods start on 128 fitted triangles and receive 480 process CPU seconds per seed and schedule. Each L-BFGS stage comprises 25 blocks of up to 20 iterations. {Volume quadrature uses degree 14 for training and degree 22 for marking.} The fixed branch retains the initial mesh. {{After each training stage on the current adaptive mesh, we record} the squared unresolved equilibrium term {(the weighted projection remainder in the loss of each method)} and freeze the network weights. We then apply D\"orfler marking to cells accounting for at least half of the full indicator, rebuild the mesh, and recompute the indicator at the frozen field. This refinement step is repeated until the squared unresolved equilibrium term is at most half of its value before refinement or the next refinement would produce more than 1,100 cells.} The timer starts before mesh and network initialization and includes loss evaluation, marking, mesh rebuilds and checkpointing. We score the last in-budget block afterwards on a separate 512-triangle mesh with degree-36 quadrature and 128 Gauss points along $\Sigma$.

\begin{figure}[h!]\centering\includegraphics[width=.95\linewidth]{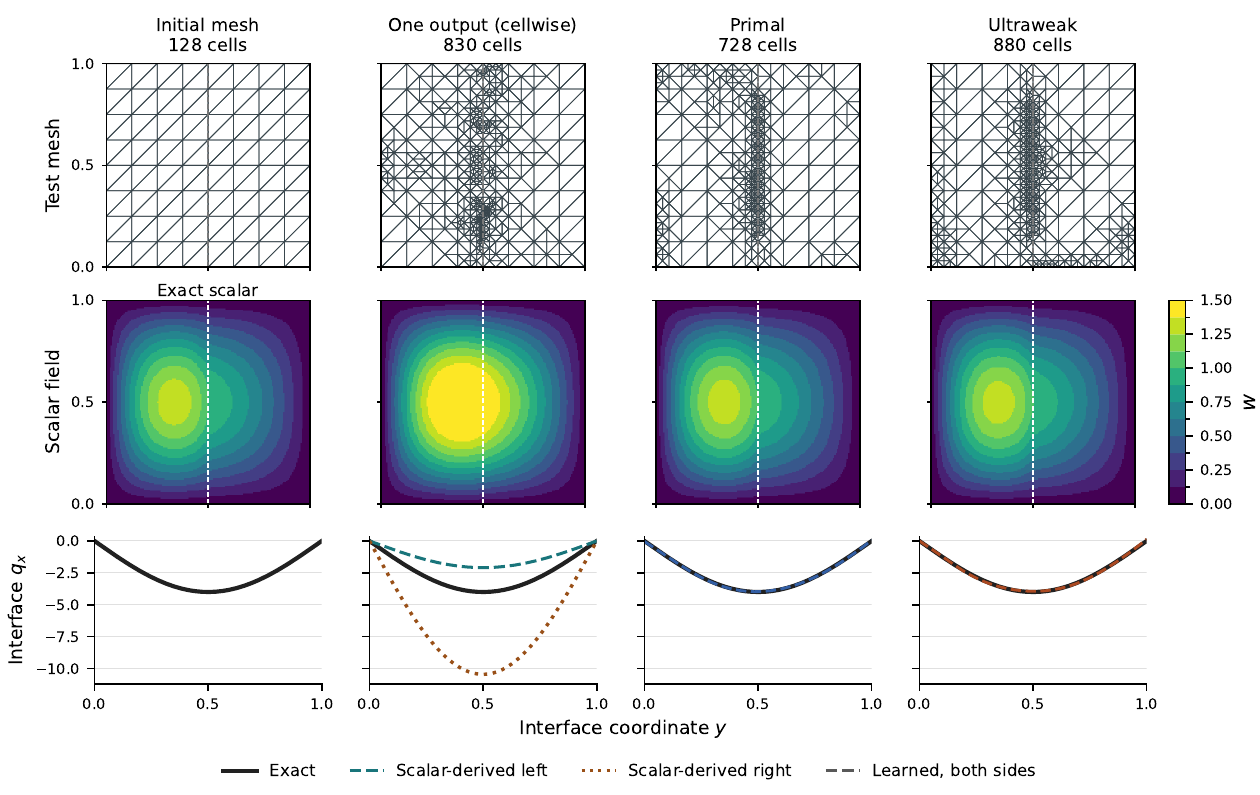}
\caption{Fitted interface, seed 31415. Top: starting mesh and adaptive endpoint meshes, with the interface marked at $x=1/2$. Middle: exact scalar and adaptive endpoint predictions on one color scale. Bottom: horizontal flux along $\Sigma$. The cellwise one-output comparator differentiates the scalar on each side and omits the transmission jump in its loss. The independent flux outputs have one trace across $\Sigma$. For both learned methods, the fixed mesh gave lower volume-flux errors in all three seeds (Table~\ref{tab:interface-summary}).}\label{fig:adaptive-main}\end{figure}
\input{numbers/interface-summary}
Holding the network weights fixed isolates the choice of flux readout. Using the independent output in place of $A\nabla w_\theta$ reduced the volume-flux error and both one-sided trace errors at \WithinImproved{} of the \WithinTotal{} primal and ultraweak endpoints (two methods, two mesh schedules, three seeds). On the fixed mesh the median left/right trace errors obtained by differentiation were \PrimalDerivedTraces{} for primal and \UltraweakDerivedTraces{} for ultraweak. The learned outputs gave \PrimalLearnedTrace{} for primal and \UltraweakLearnedTrace{} for ultraweak on either side.

Relative to the separately trained cellwise one-output comparator, both learned fluxes also gave smaller volume and trace errors for each seed and mesh schedule. Table~\ref{tab:interface-summary} reports volume and trace errors separately. The $2/3$ obstruction applies only to the traces of a differentiated smooth scalar, and the measured $L^2(\Sigma)$ trace error differs from the skeleton norm in the reliability estimate. At 480 seconds the fixed mesh gave lower volume-flux error in all six paired comparisons for primal and ultraweak. {The initial mesh already fits the interface. Refining the test mesh increases the cost of each loss evaluation without enlarging the neural trial class. At the common budget, the adaptive runs ended with 671--728 cells for primal and 848--1,002 cells for ultraweak and completed only about 27--31\% and 21--23\%, respectively, of the loss-and-gradient closure evaluations of the corresponding fixed runs. This suggests a trade-off between test resolution and optimization within the budget, rather than a general preference for fixed meshes. In contrast to the outflow-layer experiment, refinement here was not triggered by a training plateau.}

\begin{figure}[h!]\centering\includegraphics[width=.93\linewidth]{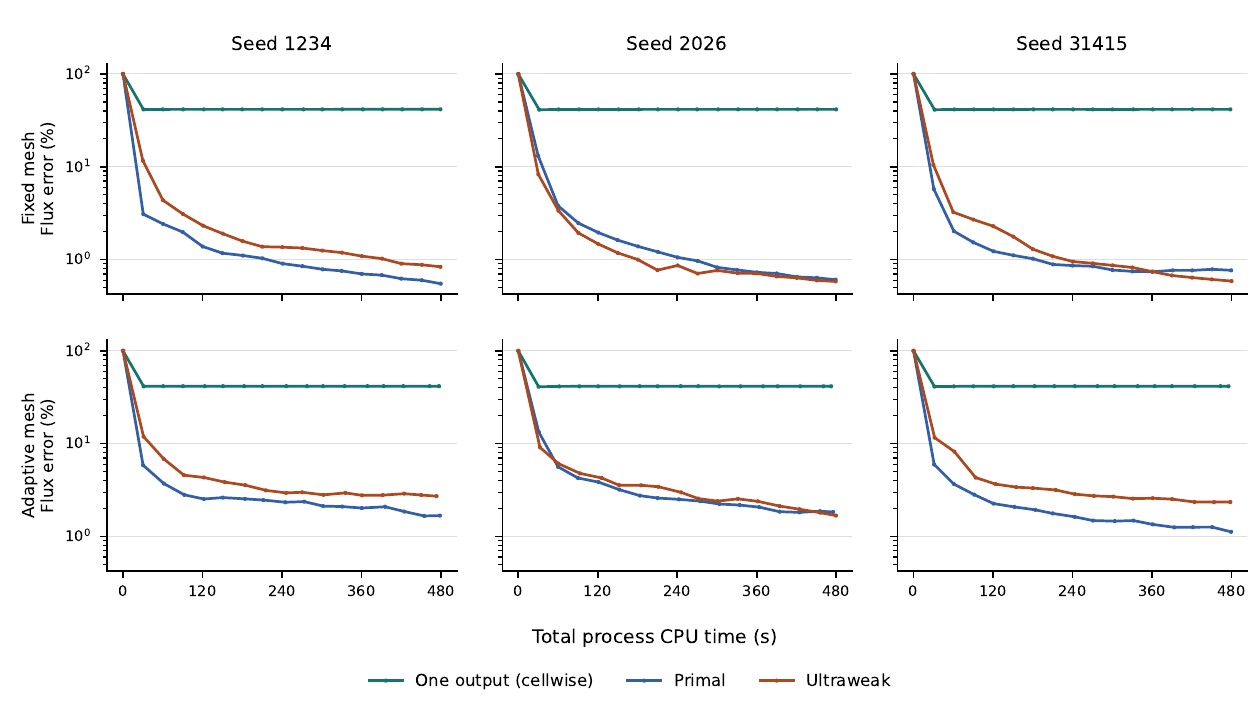}
\caption{Relative fitted-interface volume-flux error against cumulative process CPU time for all seeds, including mesh work. Top: fixed mesh. Bottom: full-indicator refinement. Dots are saved fields. Lines join consecutive observations. Primal and ultraweak use~\eqref{eq:implemented-loss} with exact scalar boundary data. The cellwise one-output comparator omits the transmission jump. The fitted-interface implementation builds only the scalar Gram blocks needed for the learned losses.}\label{fig:interface-time}\end{figure}
Figure~\ref{fig:interface-time} shows how the volume-flux errors evolved within the common CPU budget. \ComparisonFinding{}
\input{numbers/evaluation-note}
\subsection{\texorpdfstring{{Directional multiscale Poisson problem}}{Directional multiscale Poisson problem}}\label{sec:directional-poisson}

{To compare the equilibrium contributions discussed in Section~\ref{sec:objectives}, we consider Poisson with homogeneous Dirichlet conditions. Writing $S_j(t)=\sin(j\pi t)$, we take
$$
 u=B+H,\qquad
 B=S_1(x)S_1(y),\qquad H=-\frac{S_7(x)S_1(y)+S_1(x)S_7(y)}{14},
$$
so that $f=2\pi^2 B+50\pi^2 H$. The oscillations vary rapidly in one coordinate at a time. The squared norm ratios of the high- to the low-frequency components in the scalar solution, its gradient and the forcing are $1/98$, $25/98$ and $625/98$, respectively. Thus, in the strong balance the oscillatory component has a considerably larger relative weight than in the scalar or gradient norms.}

{We use the mixed Poisson implementation from the smooth verification on a fixed mesh of $3\times3$ squares split along their rising diagonals, giving 18 triangles. All methods use the same three-output network described above, in double precision, with weak Dirichlet enforcement and Adam at learning rate $5\times10^{-4}$. The neural first-order system least-squares (NN-FOSLS) loss~\cite{cai2020deep} uses the squared $L^2(\Omega)$ norm of $r_{\mathrm{eq}}$ in place of the two scalar residual contributions in~\eqref{eq:implemented-loss}, retaining the same full constitutive and boundary terms. Primal and ultraweak use $\mathbb P_1(K)$ scalar tests. Here $h_K=\sqrt{2}/3$ for all elements, so the unresolved equilibrium contribution in~\eqref{eq:implemented-loss} is weighted by $\omega_K=2/9$. Following exploratory screening of eight configurations with seed 1234, we fixed the example before validation on fresh seeds 42, 1729 and 2718, with identical network initialization across methods for each seed. We use one CPU thread and report the final completed update within 60 process CPU seconds of training, excluding diagnostics.}

\begin{table}[!htbp]\centering\small
\caption{{Directional Poisson problem. Componentwise median relative errors (\%) over the three validation seeds. All fluxes are independently learned. Left: 60 process CPU seconds of training; right: finer-quadrature replay with 3,589 Adam updates.}}\label{tab:directional-poisson}
{
\begin{tabular}{lrrrrrr}\toprule
& \multicolumn{3}{c}{60 CPU seconds} & \multicolumn{3}{c}{Finer-quadrature replay} \\ \cmidrule(lr){2-4}\cmidrule(lr){5-7}
Method & Scalar & Gradient & Flux & Scalar & Gradient & Flux\\\midrule
NN-FOSLS  & 4.55 & 12.25 & 23.95 & 3.44 & 13.30 & 23.81\\
Primal    & 2.32 &  6.68 & 10.14 & 1.65 &  7.08 &  8.94\\
Ultraweak & 2.52 &  8.45 & 11.58 & 2.87 &  9.41 & 12.85\\
\bottomrule\end{tabular}}
\end{table}

At the common CPU budget, primal and ultraweak gave lower median scalar, gradient, and volume-flux errors than NN-FOSLS (Table~\ref{tab:directional-poisson}). {Both variational losses gave lower errors than NN-FOSLS in all three fields on each validation seed.} The loss-component diagnostics for this experiment indicate that NN-FOSLS attained the smaller strong equilibrium residual, whereas both variational losses yielded smaller constitutive and boundary terms.

{Training uses quadrature of degree 30, with the squared forcing integrated on each triangle by a $28\times28$ Duffy rule. Recomputing the relative field errors evaluated with the latter rule using a $44\times44$ rule changed them by less than $1.8\times10^{-7}$ before conversion to percentages. Some endpoint loss gradients, however, were sensitive to quadrature. A separate replay with $24\times24$ Duffy volume quadrature, 24 facet points and 3,589 Adam updates per method, evaluated with the $44\times44$ rule, retained lower median errors for both variational losses. In the replay, there was one exception in the 18 paired error comparisons: the ultraweak scalar error was $4.71\%$ against $4.24\%$ for NN-FOSLS on seed 1729. Since the replay changes both the quadrature and the stopping rule, these observations are specific to the selected problem and the tested training protocols.}
\FloatBarrier

\section{Conclusions}\label{sec:conclusion}

{We have analyzed two localizable RVPINN formulations in which a single neural network approximates both the scalar field and its diffusive flux.} In the primal formulation, the flux enters through its normal trace. In the ultraweak formulation, both fields enter as volume unknowns and induce their own traces. {We derive computable local bounds for the unresolved part of the residual and use them to construct training losses involving only first derivatives of the network outputs, without requiring $A\nabla w\in\mathbf H(\Div;\Omega)$.} For each admissible network field, under exact integration these losses provide reliable control of the weighted scalar gradient and volume-flux errors together with the corresponding trace errors. With equal unit weights, the orthogonal splitting of the ultraweak constitutive residual eliminates the vector Riesz solve, leaving only scalar Gram solves in both implemented losses. Primal and ultraweak had comparable loss-evaluation and backward-pass times on the initial fitted mesh.

The one-output reference gave the lowest median scalar, gradient, and flux errors on both smooth tests. On the $\varepsilon=0.01$ outflow layer, refining after a coarse-mesh training plateau reduced all three errors for primal and ultraweak in every seed at nine CPU minutes. At the fitted material interface, the independent flux output gave smaller volume and one-sided trace errors than differentiation of the same trained scalar at all twelve endpoints. For both formulations, continuing on the fixed interface mesh gave the lower volume-flux error in every seed at 480 CPU seconds. {For the selected directional Poisson problem, the matched comparison with NN-FOSLS gave lower median scalar, gradient and volume-flux errors for both variational losses under the two tested training protocols.}

The reliability estimates apply independently of how the optimizer terminates. Their constants may depend on the diffusion and transport coefficients. {These estimates assume exact integration; the higher-order evaluations of the physical errors in Section~\ref{sec:numerics} do not certify quadrature accuracy of the full losses. Convergence of the training and test-mesh refinement procedures and uniform stability as diffusion vanishes or coefficient contrast grows are not established. The full losses need not be efficient in the controlled error norms.} 

\section*{Code and data availability}
The code and data will be made available by the authors upon reasonable request.
\FloatBarrier\appendix

\renewcommand{\thetheorem}{\Alph{section}.\arabic{theorem}}
\renewcommand{\thesubsection}{\Alph{section}.\arabic{subsection}}
\section{Proofs and auxiliary results}\label{app:proofs}
{We write $X\lesssim Y$ when $X\le CY$ for a positive constant $C$ independent of the mesh size.}
\subsection{Stability of the two broken formulations}\label{app:stability}
\begin{proof}[Proof of Proposition~\ref{prop:primal_stability}]
{Continuity follows from the Cauchy--Schwarz and Poincar\'e inequalities and~\eqref{eq:weighted_trace_duality}, with a constant depending only on $a_{\min}^{-1}$, $b_\infty$, $c_\infty$ and $C_P$. On $H^1_0(\Omega)$, the conforming form is $a$, with $a(w,w)=\|w\|_E^2$ and $\|w\|_{1,A,\Omega}^2\le (1+C_P^2a_{\min}^{-1})\|w\|_E^2$. Hence it satisfies the conforming inf--sup condition and has trivial adjoint kernel. The trace annihilator characterization and~\eqref{eq:weighted_trace_duality} verify Assumption~2 of~\cite{carstensen2016breaking} with unit trace inf--sup constant. Theorem~3.1 of that reference then gives the broken inf--sup bound and trivial adjoint kernel, hence~\eqref{eq:primal_bnb_bounds} and surjectivity by the Banach--Ne\v{c}as--Babu\v{s}ka theorem. All constants are independent of the mesh.}
\end{proof}

\begin{proof}[Proof of Proposition~\ref{prop:ultraweak_stability}]
{Continuity follows from Cauchy--Schwarz and~\eqref{eq:weighted_trace_duality}. For the conforming inf--sup condition, consider the adjoint first-order system
$$
 A^{-1}\boldsymbol\tau+\nabla v+A^{-1}\boldsymbol b\,v=\mathbf g_1,
 \qquad \Div\boldsymbol\tau+cv=g_0,
$$
for $(\mathbf g_1,g_0)\in L^2(\Omega)^d\times L^2(\Omega)$ and $(\boldsymbol\tau,v)\in\mathbf H(\Div;\Omega)\times H^1_0(\Omega)$. Eliminating $\boldsymbol\tau$ gives
$$
 a(z,v)=(A\mathbf g_1,\nabla z)_\Omega+(g_0,z)_\Omega
 \qquad(z\in H^1_0(\Omega)).
$$
By the Lax--Milgram lemma applied to the adjoint of $a$ on $H^1_0(\Omega)$, there is a unique $v$ satisfying this equation, and coercivity yields $\|\nabla v\|_\Omega\le a_{\min}^{-1}(a_{\max}\|\mathbf g_1\|_\Omega+C_P\|g_0\|_\Omega)$. Setting $\boldsymbol\tau=A\mathbf g_1-A\nabla v-\boldsymbol b v$, the weak equation gives $\Div\boldsymbol\tau=g_0-cv$ in distributions. Hence $\boldsymbol\tau\in\mathbf H(\Div;\Omega)$, and both expressions bound the graph norm of the conforming test pair. Thus the conforming adjoint operator is a bounded isomorphism, with constants depending only on the stated coefficients and $C_P$. The conforming volume form in~\eqref{eq:ultraweak_operator} is the duality with this operator and is therefore well posed. The trace annihilators and the product of the two weighted trace dualities~\eqref{eq:weighted_trace_duality} verify Assumption~2 of~\cite{carstensen2016breaking} with unit trace inf--sup constant. Its Theorem~3.1 then yields the broken inf--sup bound and trivial adjoint kernel.}
\end{proof}

\subsection{Scalar projection estimates}\label{app:proof-0}

For the scalar $L^2(K)$ projection we use the fixed-degree approximation and trace estimates on shape-regular simplices~\cite{Ciarlet2002,BrennerScott2008,di2011mathematical}.

\begin{Lem}[Fixed-degree local projection]\label{lem:projection}
There exist constants $\Cgrad, \Cvol, \Ctr {\geq 1}$, depending only on $k$, $d$, and the shape-regularity parameter $\kappa$, such that for every $K \in \Th$ and every $v \in H^1(K)$,
\begin{align}
  \|\pi_K^k v\|_K \leq \|v\|_K, \qquad  \|\nabla \pi_K^k v\|_K &\leq \Cgrad \|\nabla v\|_K, \quad \|v - \pi_K^k v\|_K &\leq \Cvol h_K \|\nabla v\|_K, \label{eq:local_L2_projection} \\
  \|v - \pi_K^k v\|_{\partial K} &\leq \Ctr h_K^{1/2} \|\nabla v\|_K. \label{eq:local_trace_projection}
\end{align}
Consequently, $\|\Pi_{\mathrm{P}}\|_{\mathcal{L}(H^1(\Th), H^1(\Th))} \leq \max\{1, \Cgrad\}$ uniformly in $h$.
\end{Lem}

\begin{proof}
{Contractivity follows from orthogonality. The volume approximation and gradient stability follow from~\cite[Lemma~1.58]{di2011mathematical} with regularity index one, and the trace estimate follows by applying the scaled trace inequality~\cite[Lemma~1.49]{di2011mathematical} to $v-\pi_K^k v$. Summing the local stability estimates proves the global bound.}
\end{proof}

{With $e_K=v-\pi_K^k v|_K$, we use the volume weight $\omega_K$ from~\eqref{eq:volume_projection_bounds} and define the facet weight by
\begin{equation}\label{eq:robust_scalar_weights}
 \omega_{F,K} := \min\left\{\frac{h_K}{a_{\min,K}}, \frac{1}{\sqrt{a_{\min,K}}}\right\}, \qquad F \subset \partial K.
\end{equation}}
For fixed polynomial degree $k$ and a shape-regular simplicial family, Lemma~\ref{lem:projection} implies
\begin{equation}\label{eq:weighted_projection_bounds}
  \|v - \pi_K^k v\|_K^2 \leq \Cvol^2 \, \omega_K \, \|v\|_{1, A, K}^2, \qquad \|v - \pi_K^k v\|_F^2 \leq \Ctr^2 \, \omega_{F,K} \, \|v\|_{1, A, K}^2.
\end{equation}
{The volume estimate follows by combining contractivity of $I-\pi_K^k$ with~\eqref{eq:local_L2_projection} and ellipticity. For the facet estimate, the multiplicative trace inequality~\cite[Lemma~1.49]{di2011mathematical} gives
$$
 \|e_K\|_F^2\lesssim h_K^{-1}\|e_K\|_K^2+\|e_K\|_K\|\nabla e_K\|_K.
$$
Using the volume estimate and $\|\nabla e_K\|_K\le (1+\Cgrad)\|\nabla v\|_K$ gives
$$
 \|e_K\|_F^2\lesssim
 \left(h_K^{-1}\omega_K+a_{\min,K}^{-1/2}\sqrt{\omega_K}\right)
 \|v\|_{1,A,K}^2
 \lesssim \omega_{F,K}\|v\|_{1,A,K}^2.
$$
The last inequality follows by considering $h_K\le\sqrt{a_{\min,K}}$ and its complement. Enlarging $\Ctr$ to account for the $d+1$ faces gives $\sum_{F\subset\partial K}\omega_{F,K}^{-1}\|e_K\|_F^2\le\Ctr^2\|v\|_{1,A,K}^2$.}

Furthermore, in the weighted norm $\|\cdot\|_{1, A, K}$, Lemma~\ref{lem:projection} yields
\begin{equation}\label{eq:weighted_projection_stability}
  \|\pi_K^k v\|_{1, A, K} \leq C_{\Pi, A, K} \|v\|_{1, A, K}, \qquad C_{\Pi, A, K} := \max\left\{1, \Cgrad \left(\frac{a_{\max,K}}{a_{\min,K}}\right)^{1/2}\right\}.
\end{equation}
{Taking the maximum of $C_{\Pi,A,K}$ gives the global bound $C_{\Pi,A}$ in~\eqref{eq:volume_projection_bounds}. By orthogonality, for any $g\in L^2(K)$,}
\begin{equation}\label{eq:projection_identity}
  (g, v - \pi_K^k v)_K = ((I - \pi_K^k)g, v - \pi_K^k v)_K.
\end{equation}

\subsection{The primal estimator with facet terms}\label{app:face}
For $w\in H^1_0(\Omega)$ and $\mathbf p\in\mathbf H(\Div;\Omega)$, the alternative to the volume complement of Section~\ref{sec:local_approximation_estimates} requires
\begin{equation}\label{eq:primal_residual_regularities}
  A\nabla w|_K \in \mathbf{H}(\Div; K), \qquad (\mathbf p - A\nabla w) \cdot \mathbf{n}_K \in L^2(\partial K) \qquad \forall\,K \in \Th,
\end{equation}
{These conditions concern only the approximation, not the exact solution. They hold, for example, if $A|_K\in W^{1,\infty}(K;\mathbb R_{\mathrm{sym}}^{d\times d})$, $w|_K\in H^2(K)$ and $\mathbf p|_K\in H^1(K)^d$.}

Define the cell equilibrium operator and its element-side normal-flux discrepancy by
\begin{align}
  \mathcal R_K(w) &:= f + \Div(A\nabla w) - \boldsymbol{b} \cdot \nabla w - c w \qquad \text{in } K, \label{eq:primal_equilibrium_residual} \\
  j_{\partial K}(w,\mathbf p) &:= (\mathbf p - A\nabla w) \cdot \mathbf{n}_K \qquad \text{on } \partial K. \label{eq:primal_flux_mismatch}
\end{align}
Integrating~\eqref{eq:primal_first_derivative_residual} by parts elementwise yields the residual decomposition
\begin{equation}\label{eq:primal_three_outputs_residual_decomposition}
  \langle R_{\mathrm{P}}(\mathcal T_{\mathrm P}(w,\mathbf p)), v \rangle = \sum_{K \in \Th} \big((\mathcal R_K(w), v)_K + (j_{\partial K}(w,\mathbf p), v)_{\partial K}\big) \qquad \forall\,v \in \VP.
\end{equation}

Each side of an interior facet contributes separately because broken tests have independent traces. Exterior facets contribute because those tests are unrestricted on the boundary. The resulting bound uses
\begin{equation}\label{eq:primal_rho_three_outputs}
  \rho_{\mathrm{P}, A}^{\sharp}(w, \mathbf p)^2 := \sum_{K \in \Th} \left[ \omega_K \|(I - \pi_K^k) \mathcal R_K(w)\|_K^2 + \sum_{F \subset \partial K} \omega_{F,K} \|j_{\partial K}(w,\mathbf p)\|_F^2 \right].
\end{equation}
{The discrete Riesz problem for $\eta_{\mathrm P}$ is unchanged. The weights~\eqref{eq:robust_scalar_weights} improve upon the standard diffusive scaling for $h_K>\sqrt{a_{\min,K}}$. The constants $\Cvol$ and $\Ctr$ enter the reliability constant below; unit prefactors in~\eqref{eq:primal_rho_three_outputs} do not assert known exact trace constants.}

\begin{theorem}[Primal reliability]\label{thm:primal_estimator}
Let $\mathbf{q}^* := A\nabla u$ denote the exact diffusive flux. Under the model, mesh, and regularity assumptions above, every admissible pair $(w, \mathbf p)$ satisfies
\begin{align}
  \mu_{\mathrm{P}}(w, \mathbf p) &\leq C_{\rho, \mathrm{P}} \, \rho_{\mathrm{P}, A}^{\sharp}(w, \mathbf p), \qquad C_{\rho, \mathrm{P}} := (\Cvol^2 + \Ctr^2)^{1/2}, \label{eq:primal_three_outputs_mu_rho} \\
  \frac{\eta_{\mathrm{P}}(w, \mathbf p)}{\alpha_{\mathrm{P}, A}} &\leq \mathcal{E}_{\mathrm{P}, A}(w, \mathbf p) \leq \frac{C_{\Pi, A} \eta_{\mathrm{P}}(w, \mathbf p) + C_{\rho, \mathrm{P}} \rho_{\mathrm{P}, A}^{\sharp}(w, \mathbf p)}{\beta_{\mathrm{P}, A}}, \label{eq:primal_estimator_three_outputs}
\end{align}
with $\mathcal{E}_{\mathrm P,A}$ defined in~\eqref{eq:primal_controlled_error}.
\end{theorem}

\begin{proof}
{For $v\in\VP$ set $e_K=(I-\pi_K^k)v|_K$. Using~\eqref{eq:primal_three_outputs_residual_decomposition}, orthogonality~\eqref{eq:projection_identity}, and the weighted bounds~\eqref{eq:weighted_projection_bounds}, Cauchy--Schwarz over facets and cells yields
$$
 \big|\langle R_{\mathrm P}(\mathcal T_{\mathrm P}(w,\mathbf p)),v-\Pi_{\mathrm P}v\rangle\big|
 \le (\Cvol^2+\Ctr^2)^{1/2}\rho_{\mathrm P,A}^{\sharp}(w,\mathbf p)\|v\|_{\VP,A}.
$$
Taking the supremum and applying Propositions~\ref{prop:abstract_estimator} and~\ref{prop:primal_stability} proves the estimates.}
\end{proof}

\subsection{Weighted vector projection estimates}\label{app:proof-1}

\begin{Lem}[Weighted local graph-distance complement]\label{lem:ultraweak_graph_complement}

Let $\mathbf s\in L^2(K)^d$ and define $\delta_{A,\ell,K}(\mathbf s)$ by~\eqref{eq:ultraweak_graph_distance}. For every $\boldsymbol\tau\in\mathbf H(\Div;K)$,
\begin{equation}\label{eq:ultraweak_graph_bound}
  \big|(\mathbf{s}, (I - P_K^{\Div, A})\boldsymbol{\tau})_K\big| \leq \delta_{A,\ell,K}(\mathbf{s}) \, \|\boldsymbol{\tau}\|_{\Div, A^{-1}, K}.
\end{equation}
Moreover, if $\{\boldsymbol{\zeta}_a\}_{a=1}^{n_K}$ is a local basis of $\mathbb{RT}_\ell(K)$ and we define the local Gram matrix $G_{\Div, A, K} \in \mathbb{R}^{n_K \times n_K}$ and load vector $\mathsf{m}_K \in \mathbb{R}^{n_K}$ by
\begin{equation}\label{eq:ultraweak_graph_matrix}
  (G_{\Div, A, K})_{ab} := (A^{-1}\boldsymbol{\zeta}_b, \boldsymbol{\zeta}_a)_K + (\Div\boldsymbol{\zeta}_b, \Div\boldsymbol{\zeta}_a)_K, \qquad (\mathsf{m}_K)_a := (\mathbf{s}, \boldsymbol{\zeta}_a)_K,
\end{equation}
then $\delta_{A,\ell,K}(\mathbf{s})$ admits the closed-form representation
\begin{equation}\label{eq:ultraweak_graph_computable}
  \delta_{A,\ell,K}(\mathbf{s})^2 = \|A^{1/2}\mathbf{s}\|_K^2 - \mathsf{m}_K^{\mathsf{T}} G_{\Div, A, K}^{-1} \mathsf{m}_K.
\end{equation}
\end{Lem}

\begin{proof}
Set $\mathbf{e}_{\boldsymbol{\tau}} := (I - P_K^{\Div, A})\boldsymbol{\tau}$. By the weighted graph orthogonality~\eqref{eq:hdiv_projection},
$$
(A^{-1}\mathbf{e}_{\boldsymbol{\tau}}, \mathbf{z}_h)_K + (\Div\mathbf{e}_{\boldsymbol{\tau}}, \Div\mathbf{z}_h)_K=0 \quad (\mathbf z_h\in\mathbb{RT}_\ell(K)),
$$
and $\|\mathbf{e}_{\boldsymbol{\tau}}\|_{\Div, A^{-1}, K} \leq \|\boldsymbol{\tau}\|_{\Div, A^{-1}, K}$. Writing $\mathbf{s}=A^{-1}(A\mathbf{s})$ and using the preceding orthogonality gives
\begin{equation*}
  (\mathbf{s}, \mathbf{e}_{\boldsymbol{\tau}})_K = \big(A^{-1/2}(A\mathbf{s} - \mathbf{z}_h), A^{-1/2}\mathbf{e}_{\boldsymbol{\tau}}\big)_K - (\Div\mathbf{z}_h, \Div\mathbf{e}_{\boldsymbol{\tau}})_K.
\end{equation*}
Applying the Cauchy--Schwarz inequality and minimizing over $\mathbf{z}_h \in \mathbb{RT}_\ell(K)$ proves~\eqref{eq:ultraweak_graph_bound}. Expanding $\mathbf{z}_h = \sum_{a=1}^{n_K} c_a \boldsymbol{\zeta}_a$ {with coefficient vector $\mathsf c=(c_a)_{a=1}^{n_K}$} in~\eqref{eq:ultraweak_graph_distance} yields the strictly convex quadratic objective $\|A^{1/2}\mathbf{s}\|_K^2 - 2\mathsf{m}_K^{\mathsf{T}}\mathsf{c} + \mathsf{c}^{\mathsf{T}} G_{\Div, A, K} \mathsf{c}$, whose unique minimizer $\mathsf{c} = G_{\Div, A, K}^{-1}\mathsf{m}_K$ yields~\eqref{eq:ultraweak_graph_computable}.
\end{proof}

\begin{proof}[Proof of Theorem~\ref{thm:ultraweak_estimator}]
For any $(\boldsymbol{\tau}, v) \in \VU$, applying~\eqref{eq:ultraweak_residual_decomposition}, $L^2(K)$-orthogonality~\eqref{eq:projection_identity}, Lemma~\ref{lem:ultraweak_graph_complement}, and the first bound in~\eqref{eq:weighted_projection_bounds} gives
\begin{align*}
  \big|\langle R_{\mathrm{U}}(\mathcal T_{\mathrm{U}}(w,\mathbf p)), (I-\Pi_{\mathrm{U}})(\boldsymbol{\tau},v)\rangle\big|
  &\leq \sum_{K\in\Th}\Big(
  \delta_{A,\ell,K}\big((A^{-1}\mathbf d)|_K\big)\|\boldsymbol{\tau}\|_{\Div,A^{-1},K}
  \\
  &\qquad\qquad+\Cvol\omega_K^{1/2}\|(I-\pi_K^k)r_{\mathrm{eq,U}}|_K\|_K\|v\|_{1,A,K}
  \Big) \\
  &\leq C_{\rho,\mathrm U}\,\rho_{\mathrm{U},A}^{\sharp}(w,\mathbf p)
  \|(\boldsymbol{\tau},v)\|_{\VU,A}.
\end{align*}
by the discrete Cauchy--Schwarz inequality. Taking the supremum over $0 \ne (\boldsymbol{\tau}, v) \in \VU$ yields~\eqref{eq:ultraweak_mu_rho_bound}, and combining Proposition~\ref{prop:abstract_estimator} with Proposition~\ref{prop:ultraweak_stability} establishes~\eqref{eq:ultraweak_a_posteriori_estimator}.
\end{proof}

\subsection{Boundary lifting and reliability}\label{app:boundary-proof}
\begin{proof}[Proof of Corollary~\ref{cor:implemented}]
{Given $r_\Gamma=\gamma_\Gamma w$, choose a bounded extension $z_0\in H^1(\Omega)$ satisfying $\gamma_\Gamma z_0=r_\Gamma$ and $\|z_0\|_{H^1(\Omega)}\le 2\|r_\Gamma\|_{1/2,\Gamma}$. By the Lax--Milgram lemma, there is a unique $z_1\in H^1_0(\Omega)$ with $a(z_1,v)=-a(z_0,v)$ for all $v\in H^1_0(\Omega)$. Hence $z=z_0+z_1$ satisfies $a(z,v)=0$ and $\gamma_\Gamma z=r_\Gamma$. Coercivity on $H^1_0(\Omega)$ and continuity of $a$ on $H^1(\Omega)\times H^1_0(\Omega)$ give $\|z_1\|_{H^1(\Omega)}\lesssim\|z_0\|_{H^1(\Omega)}$. Its flux $A\nabla z$ belongs to $\mathbf H(\Div;\Omega)$ since $\Div(A\nabla z)=\boldsymbol b\cdot\nabla z+cz$, and
\begin{equation}\label{eq:pde_lifting_bound}
 \|z\|_{H^1(\Omega)}+\|A\nabla z\|_{\mathbf H(\Div;\Omega)}
 \lesssim \|r_\Gamma\|_{1/2,\Gamma}.
\end{equation}
The constant is mesh independent. Subtract the lifting $(z,A\nabla z)$ from $(w,\mathbf p)$. The resulting pair $(w-z,\mathbf p-A\nabla z)$ has zero scalar trace and the same $r_{\mathrm{eq}}$, $r_{\mathrm{eq,U}}$ and $\mathbf d$ as the original pair. In particular, both interior losses are unchanged.}

{For primal, the volume estimate of Section~\ref{sec:local_approximation_estimates} bounds the error of the homogeneous pair by a mesh-independent multiple of the square root of the interior loss. On $H^1_0(\Omega)$, the full weighted $H^1$ norm is bounded by $(1+C_P^2a_{\min}^{-1})^{1/2}\|\cdot\|_E$. For ultraweak, Theorem~\ref{thm:ultraweak_estimator}, the full-weight split~\eqref{eq:ultraweak_constitutive_split} and~\eqref{eq:advection_loss_comparison} give the corresponding bound in the ultraweak error norm. In both cases the lifting contribution, including its induced traces, is bounded using~\eqref{eq:pde_lifting_bound} and the minimum-extension norms~\eqref{eq:weighted_trace_norms}. Proposition~\ref{prop:boundary_upper} controls it by $C\kappa_\Gamma(w)$ (and it vanishes for exact boundary enforcement). The triangle inequality and Cauchy--Schwarz then yield the stated estimates.}
\end{proof}

{The same lifting argument extends the facet-based estimate of Theorem~\ref{thm:primal_estimator} to inexact boundary data, adding a mesh-independent multiple of $\kappa_\Gamma(w)$ to its right-hand side, with the primal embedding constant for the full weighted $H^1$ norm. Indeed, under~\eqref{eq:primal_residual_regularities}, the lifting preserves the elementwise flux regularity and leaves $\mathcal R_K(w)$ and $j_{\partial K}(w,\mathbf p)$ unchanged.}

\subsection{Boundary trace estimate used in the weak loss}\label{sec:weak_boundary_upper}
\begin{proof}[Proof of Proposition~\ref{prop:boundary_upper}]
{Under the Scott--Zhang patch hypotheses, the bound is precisely the estimate of~\cite[Lemma~10 and Remark~11]{fuhrer2025posteriori}, based on the boundary projection estimates of~\cite[Section~3]{aurada2013projection}. In $d=2$, one can avoid the extra patch hypothesis using local comparability of the boundary edges: choose the continuous piecewise polynomial $\tilde{r}_\Gamma$ of degree $m+1$ that agrees with $r_\Gamma$ at the endpoints of each edge $F$ and has tangential derivative $\pi_F^m\nabla_\Gamma r_\Gamma$. Such a polynomial exists since the projection preserves constants. The edge differences vanish at the endpoints. Poincar\'e's inequality and interpolation of their zero extensions yield
$$
 \|r_\Gamma-\tilde{r}_\Gamma\|_{1/2,\Gamma}^2
 \lesssim\sum_{F\in\mathcal F_\Gamma}h_F\|(I-\pi_F^m)\nabla_\Gamma r_\Gamma\|_F^2.
$$
Here the squared norm of the sum of the zero extensions is bounded by the sum of their squared norms up to a constant, by the double-integral representation of $H^{1/2}(\Gamma)$ (at any pair of boundary points at most two edge extensions contribute). Writing $h_F$ also for the piecewise constant boundary mesh size, a discrete inverse inequality and the local Poincar\'e inequality give
$$
 \|\tilde{r}_\Gamma\|_{1/2,\Gamma}
 \lesssim\|h_F^{-1/2}\tilde{r}_\Gamma\|_\Gamma
 \lesssim\kappa_\Gamma(w).
$$
The triangle inequality concludes the proof.}
\end{proof}

For inhomogeneous Dirichlet data $g_D\in H^1(\Gamma)$, the same estimate applies to $r_\Gamma=\gamma_\Gamma w-g_D$. Note that $\kappa_\Gamma(w)$ bounds the fractional trace norm up to the constant $C_\Gamma$: no efficiency bound $\kappa_\Gamma(w) \lesssim \|r_\Gamma\|_{1/2,\Gamma}$ holds in general. {For instance, a fixed nonzero constant $r_\Gamma$ has a fixed $H^{1/2}(\Gamma)$ norm, whereas $\sum_{F\in\mathcal F_\Gamma}h_F^{-1}\|r_\Gamma\|_F^2$ grows under uniform mesh refinement.} Likewise, a bare $h_F^{-1}\|r_\Gamma\|_F^2$ penalty without the tangential gradient complement does not guarantee an $H^{1/2}(\Gamma)$ upper bound.

\bibliographystyle{plainnat}
\bibliography{refs}
\end{document}

%% file: numbers/findings.tex
\newcommand{\SmoothFinding}{Across all twelve learned-flux runs the relative errors were 0.077\%--0.293\% for the scalar, 0.441\%--1.29\% for its gradient and 0.728\%--2.22\% for the independent flux. The one-output reference had the lowest median errors in all three fields on both problems. Individual seed rankings varied.}

\newcommand{\ComparisonFinding}{Among the learned fluxes, primal had lower volume error than ultraweak in 1 of three fixed-mesh pairs and 2 of three adaptive pairs. Its adaptive trace error was lower in 1 of three pairs.}

%% file: numbers/paired-comparisons.tex
\newcommand{\ShownSplitFlux}{98.75\%}
\newcommand{\ShownSplitTime}{192.86}
\newcommand{\PrimalLayerRange}{6.0\%--17.3\%}
\newcommand{\PrimalDerivedTraces}{55.0\%/125.1\%}
\newcommand{\PrimalLearnedTrace}{0.290\%}
\newcommand{\UltraweakLayerRange}{3.8\%--12.5\%}
\newcommand{\UltraweakDerivedTraces}{55.9\%/120.8\%}
\newcommand{\UltraweakLearnedTrace}{0.521\%}
\newcommand{\ShownFixed}{0.66\%}
\newcommand{\ShownAdaptive}{100.08\%}
\newcommand{\WithinTotal}{12}
\newcommand{\WithinImproved}{12}

%% file: numbers/smooth-summary.tex
\begin{table}[!htbp]\centering\small
\caption{Smooth verification. Componentwise median relative errors (\%) over three matched seeds at the lowest sampled training loss. Flux is derived for one output and learned for primal and ultraweak.}\label{tab:smooth-summary}
\begin{tabular}{lrrrrrr}\toprule
& \multicolumn{3}{c}{Poisson, weak boundary} & \multicolumn{3}{c}{Smooth ADR, exact boundary} \\ \cmidrule(lr){2-4}\cmidrule(lr){5-7} Method & Scalar & Gradient & Flux & Scalar & Gradient & Flux\\\midrule
One output & 0.086 & 0.339 & 0.339 & 0.009 & 0.033 & 0.033\\
Primal & 0.103 & 0.462 & 0.810 & 0.188 & 1.03 & 1.43\\
Ultraweak & 0.097 & 0.502 & 1.02 & 0.263 & 1.25 & 2.20\\
\bottomrule\end{tabular}\end{table}

%% file: numbers/smooth-loss-ranges.tex
for Poisson, $1.15$--$1.22$ (primal) and $0.97$--$1.04$ (ultraweak); for smooth ADR, $1.26$--$1.31$ (primal) and $1.06$--$1.07$ (ultraweak).

%% file: numbers/layer-summary.tex
\begin{minipage}{\linewidth}\centering\small
\captionof{table}{Outflow layer at nine process CPU minutes. Global relative errors (\%) are componentwise medians over seeds 1234, 2026 and 31415. Figure~\ref{fig:random-layer} shows seed 31415. For primal and ultraweak, refinement reduced all three errors relative to fixed continuation in every seed.}\label{tab:layer-summary}
\begin{tabular}{lrrrrrr}\toprule
& \multicolumn{3}{c}{Fixed mesh} & \multicolumn{3}{c}{Adaptive mesh} \\ \cmidrule(lr){2-4}\cmidrule(lr){5-7} Method & Scalar & Gradient & Flux & Scalar & Gradient & Flux\\\midrule
One output & 1.10 & 1.14 & 1.14 & 96.51 & 99.54 & 99.54\\
Primal & 1.49 & 2.70 & 2.32 & 1.16 & 2.38 & 2.06\\
Ultraweak & 1.49 & 2.73 & 2.35 & 1.16 & 2.33 & 2.05\\
\bottomrule\end{tabular}\end{minipage}

%% file: numbers/interface-summary.tex
\begin{table}[H]\centering\small
\caption{Fitted interface at 480 process CPU seconds. Componentwise median relative errors (\%) over three seeds. The cellwise one-output loss omits the transmission jump. Both traces use the positive horizontal direction. The rows compare separately trained models. The paragraph below compares the learned flux with the flux obtained by differentiating the same trained scalar field.}\label{tab:interface-summary}
\begin{tabular}{llrrrrr}\toprule
Mesh & Method & Scalar & Gradient & Volume flux & Left trace & Right trace\\\midrule
Fixed & One output (cellwise) & 33.33 & 41.53 & 41.53 & 47.74 & 161.32\\
 & Primal & 0.166 & 2.61 & 0.606 & 0.290 & 0.290\\
 & Ultraweak & 0.145 & 1.85 & 0.586 & 0.521 & 0.521\\
Adaptive & One output (cellwise) & 33.30 & 41.50 & 41.50 & 47.76 & 161.20\\
 & Primal & 0.753 & 5.58 & 1.68 & 1.33 & 1.33\\
 & Ultraweak & 0.904 & 5.86 & 2.35 & 1.28 & 1.28\\
\bottomrule\end{tabular}\end{table}

%% file: numbers/evaluation-note.tex
On the initial fitted mesh (128 triangles), one complete training-loss evaluation and parameter backward pass cost 48.1, 27.3, 27.6 ms for one output, primal and ultraweak, respectively {(median of six state-specific medians, with 18 repeats per state; the six common states are the initial and final fixed-mesh primal networks for the three seeds, with matched parameters in the three methods)}. The six paired primal/ultraweak median time ratios ranged from 0.97 to 1.03. These measurements exclude optimizer updates and mesh work. Figure~\ref{fig:interface-time} includes both.